\documentclass[12pt]{amsart}
\usepackage[T2A,T1]{fontenc}
\usepackage[cp1251]{inputenc}		
\usepackage{ucs}
\usepackage[russian,english]{babel}	
\usepackage{amssymb}
\usepackage{ dsfont }
\usepackage{multirow}
\usepackage{amsthm}
\usepackage{tikz}
\usepackage{amsmath}
\usepackage{graphicx}
\usepackage{wrapfig}
\usepackage{caption}
\usepackage[left=2.5cm,right=2.5cm,top=2.4cm,bottom=2.4cm,bindingoffset=0cm]{geometry}
\usepackage{enumerate}
\usepackage{makecell}	
\newtheorem{state}{Statement}[section]
\newtheorem{T}{Theorem}
\newtheorem{cor}{Corollary}

\newtheorem{lemm}[state]{Lemma}
\newtheorem{lemma}[state]{Lemma}
\newtheorem{prop}[state]{Proposition}

\makeatletter
\newcommand*{\rom}[1]{\expandafter\@slowromancap\romannumeral #1@}
\makeatother	

\renewcommand {\arraystretch} {1.5} 

\newcommand{\Aut}{\operatorname{Aut}}
\newcommand{\Inndiag}{\operatorname{Inndiag}}
\newcommand{\Outdiag}{\operatorname{Outdiag}}

\begin{document}

% \makeatletter 
% \def\@seccntformat#1{\csname the#1\endcsname. } 
% \def\@biblabel#1{#1.} 

% \makeatother

\title [On recognition of $E_6(q)$ and ${^2}E_6(q)$ by the Gruenberg--Kegel graph]{On recognition of finite simple groups $E_6(q)$ and ${^2}E_6(q)$ by the Gruenberg--Kegel graph}

\author{Natalia~V.~Maslova, Viktor~V.~Panshin, and Alexey~M.~Staroletov}
\address{Natalia Vladimirovna Maslova\newline Krasovskii Institute of Mathematics and Mechanics UB RAS,\newline
16, S. Kovalevskaja str.,
Yekaterinburg, 620108, Russia\newline
Ural Federal University,\newline
19, Mira str., Yekaterinburg, 620002, Russia \newline
ORCID: 0000-0001-6574-5335}
\email{butterson@mail.ru}
\address{Viktor Vladimirovich Panshin \newline
Novosibirsk State University, \newline
1, Pirogova str., Novosibirsk, 630090, Russia\newline
Sobolev Institute of Mathematics, \newline
4, Acad. Koptyug ave., Novosibirsk, 630090, Russia \newline
ORCID: 0000-0002-1934-6621}
\email{v.pansh1n@yandex.ru}
\address{Alexey Mikhailovich Staroletov \newline
Sobolev Institute of Mathematics, \newline
4, Acad. Koptyug ave., Novosibirsk, 630090, Russia \newline
ORCID: 0000-0002-3914-6758}
\email{staroletov@math.nsc.ru}

\begin{abstract}
The {\it Gruenberg--Kegel graph} $\Gamma(G)$ of a finite group $G$ is the graph whose vertex set is the set of prime divisors of the order of $G$, and in which two
distinct vertices $r$ and $s$ are adjacent if and only if $G$ contains an element of order $rs$. 
Let $L$ be a simple group isomorphic to $E_6(q)$ or ${^2}E_6(q)$, where $q$ is a power of a prime $p$. 
We describe all finite groups $G$ such that $\Gamma(G)=\Gamma(L)$. 
In particular, we show that $G\simeq L$ if $p=3$, while for the remaining $p$ it is true that $G$ is isomorphic to a group $H$ such that $L\leq H\leq\Aut L$ and $H/L$ is a cyclic 3-group not containing graph automorphisms of $L$.

\end{abstract}
	
\maketitle

%\newpage
%\section{TO DO LIST:}
%1. Lemma, chtoby pokazat' chto u factorov $E^{\pm}_6$ takaya zhe xaracteristika, kak u ishodnoy gruppy (DONE).

%2. Ubrat' $L^{\pm}_n (DONE),{}^2D_n (DONE).$

%3. Paper Mazurov + paper Kondrat'ev

%\newpage	
\section{Introduction}
In this paper, only finite groups are considered. Given a group $G$, denote by $\omega(G)$ the spectrum of $G$, i.e., the set of its element orders, and by $\pi(G)$ the set of prime divisors of the order of $G$.
The {\it Gruenberg--Kegel graph} (or the {\it prime graph}) $\Gamma(G)$ of $G$ is defined as a simple graph with vertex set $\pi(G)$, where two distinct vertices $p$ and $q$ are adjacent if and only if $pq\in\omega(G)$. 

The structure of $\Gamma(G)$ can have a strong influence on the structure of $G$, e.g., Gruenberg and Kegel, who introduced this graph, obtained restrictions on the structure of groups with disconnected Gruenberg--Kegel graph.
This result was published later by Williams~\cite[Theorem A]{Williams}. Even the absence of a single edge in $\Gamma(G)$ leads to significant restrictions on $G$ according to \cite[Theorem 1]{Chigira} and \cite[Theorem A]{MalleMoretoNavarro}.

We are interested in the following general question: to what extent does $\Gamma(G)$ of a group $G$ determine the group itself within the class of all finite groups?
Denote by $h_\Gamma(G)$ the greatest cardinality of a set of pairwise nonisomorphic groups having the same Gruenberg--Kegel graph as $G$. We say that the {\it recognition problem {\rm(}by Gruenberg--Kegel graph{\rm})} is 
solved for $G$ if the number $h_\Gamma(G)$ is known, and when $h_\Gamma(G)$ is finite, the corresponding groups for $G$ are described. A group $G$ is said to be {\it recognizable {\rm(}by Gruenberg--Kegel graph{\rm)}} if $h_\Gamma(G)=1$ and is {\it almost recognizable {\rm(}by Gruenberg--Kegel graph{\rm)}} if $h_\Gamma(G)>1$ is finite.
It is proved in \cite[Theorem 1.3]{CaMas} that if $h_\Gamma(G)$ is finite, then $G$ is a almost simple group, i.e., is the {\it socle} of $G$ is a nonabelian simple group.  Therefore, the recognition problem is of interest only for almost simple groups and, primarily, for simple groups. 

Note that one can try to recognize a group by other arithmetic characteristics, e.g., the spectrum of a group.
The corresponding problem for a group $G$ is about finding the number $h_\omega(G)$ of pairwise nonisomorphic groups having the same spectra as $G$. The solution to this problem was recently completed in~\cite{GSV26}. 
Note that if $G$ and $H$ are finite groups such that $\omega(G)=\omega(H)$, then $\Gamma(G)=\Gamma(H)$, so finiteness of $h_\Gamma(G)$ implies the finiteness of $h_\omega(G)$.
The converse is not true in general. Denote the alternating group of degree $n$ by $A_n$.
It is easy to see that  $\Gamma(A_5)=\Gamma(A_6)$, 
while $h_\omega(A_5)=1$ and $h_\omega(A_6)=\infty$ \cite{BrandlShi}, so $h_\Gamma(A_5)=h_\Gamma(A_6)=\infty$. 
It is known that if $G$ is a group, then $\Gamma(G)$ has at most six connected components~\cite{Ko89,Williams}.
The recognition problem by Gruenberg--Kegel graph is well-studied for simple groups whose Gruenberg--Kegel graph has at least three connected components, see~\cite{Za13,Za13,MaPaSta} and references therein. Many related results are also listed in \cite{CaMas,Mas_surv}.
In this paper, we solve the recognition problem for simple groups 
$E_6(q)$ and ${}^2E_6(q)$. Note that the Gruenberg--Kegel graph of these groups has two connected components. In fact, the problem has already been solved for $q=2,3$ in \cite{Ko21,GuKoMa21,KhMaPaSt21}.
%Neither of these results are not used in further reasoning. 
Note that the recognition-by-spectrum problem for groups $E_6(q)$ and ${}^2E_6(q)$ was completed in \cite{Zv16}.

We shall use the abbreviation $E_6^\varepsilon(q)$ for $\varepsilon\in\{+,-\}$, where $E^+_6(q):=E_6(q)$ and $E^-_6(q):={}^2E_6(q)$. 
The main result is the following.
\begin{T}\label{Theorem} 
Suppose that $L$ is isomorphic to $E^\varepsilon_6(q)$,
where $q$ is a power of a prime $p$ and $\varepsilon\in\{+,-\}$. 
Suppose that $G$ is a finite group such that $\Gamma(G)=\Gamma(L)$.
If $p=3$, then $G\simeq L$, while if $p\neq 3$, then 
$G$ is isomorphic to a group $H$ such that $L\leq H\leq\Aut L$ and 
$H/L$ is a cyclic $3$-group not containing graph automorphisms. 
Moreover, each such group $H$ satisfies the condition $\Gamma(H)=\Gamma(L)$.
\end{T}

A more detailed description of groups $G$ is given in Section 5, where this theorem is proved. As a corollary of the main result we obtain explicit values for $h(E^\pm_6(q))$.

\begin{cor}\label{cor:1}
Suppose that $L\simeq E^\varepsilon_6(q)$, where $q=p^k$
for a prime $p$ and $\varepsilon\in\{+,-\}$. 
Let $3^m$ be the highest power of $3$ dividing $k$. Then the following statements are true.
\begin{enumerate}[$(i)$]
\item If $p=3$, then $h(L)=1$.
\item If $p\neq 3$ and $3$ does not divide $q-\varepsilon 1$,
then $h(L)=m+1$.
\item If $3$ divides $q-\varepsilon 1$, then $h(L)=2m+1$.
\end{enumerate}
\end{cor}

The paper is organized as follows. Section 2 is devoted to auxiliary results on number theory and linear actions of groups. In Section 3, we collect useful information on Gruenberg--Kegel graphs of finite groups. In Section 4, we prove the almost recognizability of groups $E^\pm_6(q)$, while the main theorem and Corollary~\ref{cor:1} are proved in Section 5.
			
\section{Preliminaries: number theory and group actions}

If $n$ is an integer, then the set of all its prime divisors is denoted by $\pi(n)$. For a set of primes $\pi$, the largest divisor $m$ of $n$ such that $\pi(m)\subseteq\pi$ is denoted by $(n)_\pi$ and  is called the {\it $\pi$-part} of $n$. By $\pi'$ we denote the set of primes which do not belong to $\pi$. If $\pi=\{p\}$ for a prime $p$, then we will write $(n)_p$ and $(n)_{p'}$ instead of $(n)_{\{p\}}$ and $(n)_{\{p\}'}$, respectively.

For a set of nonzero integers $n_1,\ldots,n_k$,
we denote by $(n_1,\ldots,n_k)$ and $[n_1,\ldots,n_k]$
their greatest common divisor and least common multiple, respectively.

If $n$ is an integer and $r$ is an odd prime with $(r, n) = 1$, then $e(r, n)$ denotes the multiplicative order of $n$ modulo $r$. Given an odd integer $n$, we put $e(2, n) = 1$ if $n\equiv1\pmod4$,
and $e(2, n) = 2$ otherwise. Fix an integer $a$ with $|a|>1$. A prime $r$ is said to be a {\it primitive prime divisor} of $a^i-1$ if $e(r,a)=i$. We write $r_i(a)$ to denote some primitive prime divisor of $a^i-1$, if such a prime exists, and $R_i(a)$ to denote the set of all such divisors. For $i\neq2$, the product of all primitive divisors of $a^i-1$ taken with multiplicities is denoted by $k_i(a)$. Put $k_2(a)=k_1(-a)$. We will use that $k_9(a)=\frac{a^6+a^3+1}{(a-1,3)}$ and $k_{12}(a)=a^4-a^2+1$, which can be shown using the definition.

It is known that primitive prime divisors exist for almost all pairs $(a, i)$.

\begin{lemm}{\rm(}Bang--Zsigmondy{\rm)}\label{zsigm}~\cite{Zs92,Bang}
Let $a$ be an integer and $|a|>1$. For every positive integer $i$ the set $R_i(a)$ is nonempty, except for the pairs 
$$(a, i)\in\{(2, 1), (2, 6), (-2, 2), (-2, 3), (3, 1), (-3, 2)\}.$$
\end{lemm}	

Sometimes it is convenient to use a primitive divisor $r_i(-q)$ instead of $r_i(q)$,
for example, this helps to consider groups $E^+_6(q)$ and $E^-_6(q)$ simultaneously. The following lemma shows how the sets $R_i(q)$ and $R_i(-q)$ are related to each other.

\begin{lemm}\cite[Lemma~1.3]{Va15}
Let $a$ and $i$ be integers with $|a|>1$ and $i>0$. If $i$ is odd
then $R_i(-a)=R_{2i}(a)$ and $k_i(-a)= k_{2i}(a)$, while if $i$ is a multiple of $4$ then $R_i(-a)=R_{i}(a)$ and $k_i(-a)=k_i(a)$.
\end{lemm}
This lemma allows, in particular, omitting the sign preceding $a$ in the set $R_i(\pm a)$ when $i$ is a multiple of 4. In what follows, we will use this fact without explicitly mentioning it.	
The following two lemmas are simple consequences of Lagrange's theorem.

\begin{lemm}\label{zsigdiv} %\label{zsigdiv}
Suppose that $r\in R_i(q)$, where $r\geq3$ and $q$ is an integer such that $|q|>1$. Then the following hold.
\begin{enumerate}[$(i)$]
    \item {\rm(}Fermat's little theorem{\rm)} $r-1$ is divisible by $i$;
    \item $r$ divides $q^j-1$ for a positive integer $j$ if and only if $i$ divides $j$.
\end{enumerate}
\end{lemm} 

\begin{lemm}\cite[Lemma~6]{GrLyt12}\label{calc} 
Let $q, m,$ and $k$ be positive integers. Then $R_{mk}(q)\subseteq R_m(q^k)$. If, in addition, $(m,k)=1$, then $R_m(q)\subseteq R_m(q^k)$.
\end{lemm}

\begin{lemm}[{\rm The Nagell--Ljunggren equation, \cite{Na20}}]\label{l:nagell}
Suppose that $x$, $y$, and $k$ are positive integers.
If $x^2+x+1=y^k$, then either $k=1$ or $k=3$, $x=18$, and $y=7$.
\end{lemm}

In the remainder of this section, we list several lemmas concerning the existence of fixed nonzero vectors under actions of groups on vector spaces; such results are useful for finding elements of new orders within extensions of simple groups.

\begin{lemm}[{\rm \cite[Lemma~3.5]{Va15}}]\label{l:3.5}
Let $L$ be a simple classical group over a field of order $q$ and
characteristic $p,r\in\pi(L)$, $r^s\in\omega(P)$, where $P$ is a proper parabolic subgroup
of $L$, and $(r, 6p(q + 1)) = 1$. If $L$ acts faithfully on a vector space V over the field of characteristic $t$ distinct from $p$, then $tr^s\in\omega(V\rtimes L)$.
\end{lemm}

\begin{lemm}[{\rm \cite[Lemma~3.6]{Va15}}]\label{l:3.6}
Suppose that $v$ and $r$ are distinct primes and that $G$ is a semidirect
product of a finite $v$-group $U$ and the cyclic group $\langle g\rangle$ of order $r$. 
Suppose that $[U, g]\neq1$ and that $G$ acts faithfully on a vector space $W$ of positive characteristic $w\neq v$. Then either the natural semidirect
product $W\rtimes G$ has an element of order $rw$ or $v=2$ and $r$ is a Fermat prime.
\end{lemm}

The following result is well-known and we provide a statement that can be cited and is useful for our purposes.

\begin{lemm}{\rm \cite[Lemma 2.3]{YangGrVas}}\label{l:noncyclic}
Suppose that $G$ is a finite group, $K$ is a normal subgroup of $G$ and 
$w\in\pi(K)$. If $G/K$ has a noncyclic Sylow $t$-subgroup for some odd prime $t\neq w$, then $tw\in\omega(G)$.
\end{lemm}

We denote simple classical groups according to the Atlas of Finite Groups \cite{Atlas}. 
Along with this notation, we write $L^+_n(q)$ for $L_n(q)$ and $L^-_n(q)$ for $U_n(q)$. 

Let $S$ be a finite simple group of Lie type in characteristic $p$. Let $A$ be any abelian $p$-group with an $S$-action. An element $s \in S$ is said to be {\it unisingular} on $A$ if $s$ has a (nonzero) fixed point on $A$. The group $S$ is said to be {\it unisingular} if every element $s \in S$ acts unisingularly on every finite abelian $p$-group $A$ with an $S$-action.

\begin{lemm}[{\rm\cite[Theorem 1.3]{GuTi03}}]\label{Unisingular} A finite simple group $S$ of Lie type of characteristic $p$ is unisingular if
and only if $S$ is one of the following{\rm:}

$(i)$ $L_n^\varepsilon(p)$ with $\varepsilon \in \{+,-\}$ and $n|(p-\varepsilon 1)$ {\rm;}

$(ii)$ $O_{2n+1}(p)$, $S_{2n}(p)$ with $p$ odd{\rm;}

$(iii)$ $O_{2n}^\varepsilon (p)$ with $\varepsilon \in \{+,-\}$, $p$ odd, and $\varepsilon =(-1)^{n(p-1)/2}${\rm;}

$(iv)$ ${^2}G_2(q)$, $F_4(q)$, ${^2}F_4(q)$, $E_8(q)$ with $q$ arbitrary{\rm;}

$(v)$ $G_2(q)$ with $q$ odd{\rm;}

$(vi)$ $E_6^\varepsilon(p)$ with $\varepsilon \in \{+,-\}$ and $3|(p-\varepsilon 1)${\rm;}

$(vii)$ $E_7(p)$ with $p$ odd.
\end{lemm}

\begin{lemm}[{\rm \cite[Prop.~2]{Za13}}]\label{l:r24}
Let $G={}^3D_4(q)$ act on a nonzero vector space $V$ over a field of characteristic not dividing $q$ {\rm(}possibly, zero{\rm)}. Then each element of $G$ of order $q^4-q^2+1$ fixes on $V$ a nonzero vector.
\end{lemm}

\section{Preliminaries: Gruenberg--Kegel graphs}

In this section, we list structural results concerning groups, based on the properties of Gruenberg--Kegel graphs, as well as various facts about the Gruenberg--Kegel graphs of simple groups.

Recall that a set of pairwise nonadjacent vertices of a graph is called a {\it coclique}. Denote by $t(G)$ the greatest size of a coclique of $\Gamma(G)$. If $2\in\pi(G)$, then $t(2,G)$ denotes the greatest size of a coclique containing 2. Let $s(G)$ be the number of connected components of $\Gamma(G)$. If $|G|$ is even, then $\pi_1(G)$ stands for the set of primes in the connected component of $\Gamma(G)$ containing 2.

\begin{lemm}\label{l:vas_thm}~\cite[Prop.~1--3]{Va05}
Suppose that $G$ is a finite group with $t(G)\geq3$ and $t(2,G)\geq2$. Then the following statements hold.
\begin{enumerate}[$(1)$]
\item There exists a nonabelian simple group $S$ such that $S\unlhd \overline{G} = G/K\leq\Aut S$, where $K$ is the solvable radical of $G$ (i.e., the largest solvable normal subgroup of G).
	
\item For every coclique $\rho$ of $\Gamma(G)$ of size at least three, at most one prime in $\rho$ divides the
    product $|K|\cdot|\overline{G}/S|$. In particular, $t(S)\geq t(G)-1$.
	
\item One of the following two conditions holds:	
	\begin{enumerate}[$(3.1)$]
	    \item $S\simeq A_7$ or $L_2(q)$ for some odd $q$, and $t(S)=t(2,S)=3$.
	      \item Every prime $p\in\pi(G)$ nonadjacent to $2$ in $\Gamma(G)$ does not divide the product
     $|K|\cdot|G/S|$. In particular, $t(2, S)\geq t(2, G)$.
   \end{enumerate}
\end{enumerate}
\end{lemm}

Let $L$ be a simple classical group. Then $\operatorname{prk}(L)$ denotes the dimension of $L$ if $L$ is linear or unitary and the Lie rank of $L$ otherwise.

\begin{lemm}[{\rm \cite[Lemma~3.8]{Va15}}]\label{l:3.8} For a simple classical group $L$ over a field of order q and characteristic $p$ with $\operatorname{prk}(L) = n \ge 4$, put $$j = \begin{cases} n, \mbox{ if } L \simeq L_n(q); \\
2n-2, \mbox{ if either } L\simeq O^+_{2n}(q) \mbox{ or } L \simeq U_n(q) \mbox{ and } n \mbox{ is even}, \\
2n, \mbox{ otherwise}.
\end{cases}$$
Then $(k_j (q), |P|) = 1$ for every proper parabolic subgroup $P$ of $L$. If $i \not = j$ and
a primitive prime divisor $r_i(q)$ lies in $\pi(L)$, then there is a proper parabolic
subgroup $P$ of $L$ such that $k_i(q)$ lies in $\omega(P)$. In particular, if two distinct
primes $r, s \in \pi(L)$ do not divide the order of any proper parabolic subgroup
of $L$, then $r$ and $s$ are adjacent in $\Gamma(L)$.
\end{lemm}

\begin{lemm}[{\rm \cite[Lemma 1]{St17}}]\label{semid}
Let $N\unlhd G$ be an elementary abelian subgroup and $H = G/N$. Define an automorphism $\phi: H\rightarrow$ Aut$(N)$ as follows $n^{\phi(gN)}=n^g$. Then $\Gamma(G)=\Gamma(N\rtimes_{\phi}H)$.	
\end{lemm}

% \begin{lemm}[{\rm ~\cite[Proposition~3.1]{CaMas}}]\label{NumSimple} Let $\pi$ be a finite set of primes. The number of pairwise non-isomorphic non-abelian simple groups $S$ with $\pi(S)\subseteq\pi$ is finite, and is at most $O(|\pi|^3)$.
% \end{lemm}

Following \cite{VasVd11}, we use a compact form of graphs to describe the Gruenberg--Kegel graphs of exceptional groups of Lie type. By the compact form we mean a graph whose vertices are labeled by sets of primes. A vertex labeled by $\pi$ represents the clique of $\Gamma(G)$ such that every vertex in this clique is labeled by a prime from $\pi$. An edge
connecting two sets $\pi_1$ and $\pi_2$ represents the set of edges of $\Gamma(G)$ that connect each vertex in $\pi_1$ with each vertex in $\pi_2$. If an edge occurs under some condition, we draw such an edge with a dotted line and write the corresponding occurrence condition.
In most cases, we write the label $R_i$ for the set $R_i(q)$, and the label $p$ for the singleton set $\{p\}$. Moreover, if $G=E_6^\varepsilon(q)$, then $R_i$ is used for $R_i(\varepsilon{q})$.
Note that if a certain set in a compact form turns out to be empty, then there are no edges associated with the corresponding label, since there are no vertices for that label in the graph.

\begin{lemm}[{\rm \cite[Prop.~2.5, 3.2, and 4.5]{VasVd05}, see also \cite[Prop.~3.11]{VasVd11}}]\label{l:graph-E6}
Let $q$ be a prime power. The compact form of $\Gamma(E^{\pm}_6(q))$ is the following, where there are the edges between $3$ and the primes from $R_8(q)$ if and only if $(q-\varepsilon1)_3\ne 3$ and $p\ne3$.

%In particular, the compact form for $\Gamma(E^{\pm}_6(q))$ is the following.

\centering{
	\begin{tikzpicture}
		\tikzstyle{every node}=[draw,circle,fill=black,minimum size=4pt,
		inner sep=0pt]
		
		\draw (0,0) node (2) [label=below:$R_2$]{}
		++ (0:4.0cm) node (1) [label=below:$R_1$]{}
		++ (90:3.0cm) node (5) [label=above:$R_5$]{}
		++ (180:4.0cm) node (4) [label=above:$R_4$]{}
		++ (-135:1.0cm) node (6) [label=left:$R_6$]{}
		++ (0:5.414cm) node (33) [label=right:$R_3$]{}
		++ (-90:1.585cm) node (3) [label=right:$3$]{}
		++ (180:5.414cm) node (111) [label=left:$p$]{}
		++ (143.627:1.334cm) node (9) [label=left:$R_9$]{}
		++ (0:7.3cm) node (12) [label=right:$R_{12}$]{}
		++ (-143.627:4cm) node (8) [label=below:$R_{8}$]{}
		(2)--(1)
		(2)--(8)
		
		(2)--(111)
		(111)--(3)
		(111)--(6)
		(6)--(4)
		(4)--(3)
		
		(2)--(4)
		(2)--(5)
		(3)--(5)
		(3)--(4)
		(3)--(111)
		(3)--(33)
		(33)--(12)
		(33)--(6)
		(33)--(111)
		(33)--(2)
		(33)--(1)
		(111)--(5)
		(4)--(1)
		(4)--(111)
		
		(4)--(1)
		(6)--(3)
		(6)--(1)
		(6)--(2)
		
		(111)--(1)
		(3)--(2)
		(3)--(1);
		\draw[dashed]
		(8)--(3);
		\draw[solid]
		(5)--(1)
		(1)--(8);
		;
	\end{tikzpicture}}
\end{lemm}

\begin{lemm}[{\rm \cite[Prop,~2.5, 3.2, and 4.5]{VasVd05}, see also \cite[Prop.~3.11]{VasVd11}}]\label{graphE8}
Let $q$ be a prime power. The compact form for $\Gamma(E_8(q))$ is the following, where the arrow from $5$ to $R_4$ and the dotted edge $\{5, R_{20}\}$ indicate that the primes from $R_4(q)$ and $R_{20}(q)$ are not adjacent, but if $5\in R_4(q)$ {\rm(}i.e., $q^2\equiv -1 \pmod{5}${\rm)}, then there exist the edges between $5$ and the primes from $R_{20}(q)$. 

%In particular, the compact form for $\Gamma(E_8(q))$ is the following.
\usetikzlibrary {arrows.meta}
\centering{
	\begin{tikzpicture}
		\tikzstyle{every node}=[draw,circle,fill=black,minimum size=4pt,
		inner sep=0pt]
		
		\draw (0,0) node (1) [label=below:$R_1$]{}
		++ (60:2.0cm) node (2) [label=left:$R_2$]{}
		++ (-60:2.0cm) node (11) [label=below:$p$]{}
		++ (90:3.44cm) node (8) [label=above:$R_{8}$]{}
		++ (180:2.0cm) node (12) [label=above:$R_{12}$]{}
		++ (220:1.8cm) node (9) [label=left:$R_{9}$]{}
		++ (280:1.6cm) node (3) [label=left:$R_{3}$]{}
		++ (260:1.9cm) node (5) [label=left:$R_{5}$]{}
		++ (6:2.5cm) node (4) [label=below:$R_{4}$]{}
		++ (-6:2.5cm) node (10) [label=right:$R_{10}$]{}
		++ (100:1.9cm) node (6) [label=right:$R_{6}$]{}
		++ (80:1.6cm) node (18) [label=right:$R_{18}$]{}
		++ (250:4.2cm) node (55) [label=above:$5$]{}
		++ (-20:1.5cm) node (20) [label=below:$R_{20}$]{}
		++ (180:1.5cm) node (15) [label=below:$R_{15}$]{}
		++ (180:1.5cm) node (24) [label=below:$R_{24}$]{}
		++ (180:1.5cm) node (30) [label=below:$R_{30}$]{}
		++ (92:5.1cm) node (14) [label=left:$R_{14}$]{}
		++ (0:4.3cm) node (7) [label=right:$R_{7}$]{}
		(1)--(7)
		(2)--(7)
		(11)--(7)
		(1)--(14)
		(2)--(14)
		(11)--(14)
		(4)--(8)
		(1)--(2)
		(2)--(11)
		(11)--(1)
		(10)--(6)
		(10)--(4)
		(10)--(1)
		(10)--(2)
		(10)--(11)
		(1)--(6)
		(6)--(4)
		(6)--(2)
		(6)--(11)
		(6)--(18)
		(6)--(8)
		(6)--(12)
		(6)--(3)
		(1)--(18)
		(2)--(18)
		(11)--(18)
		(1)--(8)
		(2)--(8)
		(11)--(8)
		(3)--(8)
		(1)--(12)
		(2)--(12)
		(11)--(12)
		(4)--(12)
		(3)--(12)
		(1)--(9)
		(2)--(9)
		(11)--(9)
		(3)--(9)
		(1)--(3)
		(2)--(3)
		(11)--(3)
		(4)--(3)
		(5)--(3)
		(5)--(1)
		(5)--(2)
		(5)--(11)
		(5)--(4);
        \draw[arrows = {-Latex[width=6pt, length=6pt]}]
		(55)--(4);
		\draw[dotted]
		(55)--(20)
		;
	\end{tikzpicture}}
\end{lemm}

\begin{lemm}[{\rm \cite[Prop.~2.5, 3.2]{VasVd05}, see also \cite[Prop.~3.11]{VasVd11}}]\label{graphF4}
Let $q=2^k$, where $k$ is a positive integer.
Then the compact form for $\Gamma(F_4(q))$ is the following.

\centering{
	\begin{tikzpicture}
		\tikzstyle{every node}=[draw,circle,fill=black,minimum size=4pt,
		inner sep=0pt]
		
		\draw (0,0) node (1) [label=left:$R_1$]{}
		++ (0:2.5cm) node (2) [label=right:$R_2$]{}
		++ (270:1.0cm) node (6) [label=right:$R_6$]{}
	    ++ (180:2.5cm) node (3) [label=left:$R_3$]{}
	    ++ (52:2.0cm) node (4) [label=above:$R_4$]{}
	    ++ (270:2.3cm) node (p) [label=below:$2$]{}
	    ++ (150:2.5cm) node (12) [label=left:$R_{12}$]{}
	    ++ (0:4.3cm) node (8) [label=right:$R_{8}$]{}
	     
		(1)--(2)
		(2)--(6)
		(1)--(6)
		(2)--(3)
		(1)--(3)
		(1)--(4)
		(2)--(4)
		(1)--(p)
		(2)--(p)
		(3)--(p)
		(6)--(p)
		(4)--(p)
		;
	\end{tikzpicture}
}
\end{lemm}

\begin{lemm}[{\rm \cite[Prop.~3.3]{VasVd05} and \cite[Prop.~2.9]{VasVd11}}]\label{graph2F4}
	Let $G\simeq {}^2F_4(q)$, where $q=2^{2n+1}$, $r,s\in \pi(G)$ and $r\ne s$. Put $m_1(n)=q-1$, $m_2(n)=q+1$, $m_3(n)=q^2+1$, $m_4(n)=q^2-q+1$, $m_5(n)=q^2-\sqrt{2q^3}+q-\sqrt{2q}+1$, $m_6(n)=q^2+\sqrt{2q^3}+q+\sqrt{2q}+1$. Then $r$ and $s$ are nonadjacent in $\Gamma(G)$ if and only if one of the following conditions holds:
\begin{enumerate}
  \item [\text{\normalfont(1)}] $2=r$, $s$ divides $m_k(n)$, $s\ne3$, and $k > 2$.
  \item [\text{\normalfont(2)}] $s,r\ne2$, either $r\in m_k(n)$, $s\in m_l(n)$ and $k\ne l$, $\{k,l\}\ne \{1, 2\},~\{1, 3\}$; or $r = 3$ and $s\in m_l(n)$, where $l\in \{3,5,6\}$.
    \end{enumerate}
In particular, the compact form for $\Gamma({}^2F_4(q))$ is the following.

\centering{
	\begin{tikzpicture}
		\tikzstyle{every node}=[draw,circle,fill=black,minimum size=4pt,
		inner sep=0pt]
		
		\draw (0,0) node (1) [label=right:$\pi(q-1)$]{}
		++ (120:2.2cm) node (2) [label=right:$\pi(q^2+1)$]{}
	 %   ++ (180:2.6cm) node (3) [label=left:$\pi(q^2+1)$]{}
        ++ (240:2.2cm) node (4) [label=left:$2$]{}
        ++ (140:1.8cm) node (5) [label=left:$3$]{}
        ++ (90:1.2cm) node (6) [label=left:$\pi(q^2-q+1)\!\setminus\!\{3\}$]{}
        ++ (-12.3:5.3cm) node (7) 
        [label=right:$\pi(q+1)\!\setminus\!\{3\}$]{}
        ++ (25:1.6cm) node (8) 
        [label=right:$\pi(q^2+\sqrt{2q^3}+q+\sqrt{2q}+1)$]{}
        ++ (270:1.4cm) node (9) 
        [label=right:$\pi(q^2-\sqrt{2q^3}+q-\sqrt{2q}+1)$]{}
		(1)--(2)
		(1)--(4)
		(2)--(4)
	%	(3)--(4)
		(4)--(5)
		(5)--(6)
	%	(1)--(3)
	%	(2)--(3)
		(1)--(7)
		(5)--(7)
		;
	\end{tikzpicture}
}
\end{lemm}

\begin{lemm}[{\rm \cite[Prop.~2.5, 3.2, and 4.5]{VasVd05}, see also \cite[Prop.~3.11]{VasVd11}}]

\label{graphG2}
Let $G\simeq G_2(q)$, where $q=3^k$, $r,s\in \pi(G)$ and $r\ne s$. Then $r$ and $s$ are nonadjacent in $\Gamma(G)$ if and only if $e(r, q)$ or $e(s, q)\in\{3,6\}$.
In particular, the compact form for $\Gamma(G_2(q))$ is the following.
    
\centering{
	\begin{tikzpicture}
		\tikzstyle{every node}=[draw,circle,fill=black,minimum size=4pt,
		inner sep=0pt]
		
		\draw (0,0) node (1) [label=left:$R_1$]{}
		++ (60:2.2cm) node (2) [label=left:$R_2$]{}
		++ (-60:2.2cm) node (3) [label=right:$3$]{}
		++ (60:1.1cm) node (4) [label=right:$R_3$]{}
		++ (180:3.5cm) node (5) [label=left:$R_6$]{}
		(1)--(2)
		(1)--(3)
		(2)--(3)
		;
	\end{tikzpicture}
}
\end{lemm}

\section{Restrictions on composition factors}

The aim of this section is to prove the following statement.

\begin{prop}\label{p:quasirecognition}
Suppose that $L=E^\varepsilon_6(q)$, where $\varepsilon\in\{+,-\}$. If $G$ is a finite group such that
$\Gamma(G)=\Gamma(L)$, then 
there exists a normal nilpotent subgroup $K$ of $G$
such that, up to an isomorphism, $L\leq G/K\leq\Aut L$.
\end{prop}

Throughout this section, we assume that $L=E^\varepsilon_6(q)$, where $q=p^k$ for a prime $p$ and $\varepsilon\in\{+,-\}$,
and $G$ is a finite group such that $\Gamma(G)=\Gamma(L)$.
The proof of Proposition~\ref{p:quasirecognition} is split into several lemmas.

\begin{lemm}\label{l:restrictions-on-S}
If $K$ is the largest normal solvable subgroup of $G$, 
then the following statements are true.
\begin{enumerate}[$(i)$]
\item There exists a nonabelian simple group $S$ such that $S\unlhd \overline{G} = G/K\leq\Aut S$.
\item For every coclique $\rho$ of $\Gamma(G)$ of size at least three, at most one prime in $\rho$ divides the
product $|K|\cdot|\overline{G}/S|$. In particular, $t(S)\geq 4$.
\item Every prime $p\in\pi(G)$ nonadjacent to $2$ in $\Gamma(G)$ does not divide the product
$|K|\cdot|\overline{G}/S|$. In particular, $t(2, S)\geq 3$.
\item All elements of $R_9(\varepsilon{q})$ 
are coprime to $|K|\cdot|\overline{G}/S|$ and form a connected component of $\Gamma(S)$.
\item All elements of $R_{12}(q)$
belong to $\pi(S)$, are coprime to $|K|\cdot|\overline{G}/S|$, and nonadjacent to $2$ in $\Gamma(S)$.
\item $K$ is a nilpotent group.
\end{enumerate}
\end{lemm}
\begin{proof}
By Lemma~\ref{l:graph-E6}, we see that 
$t(L)=5$ and $t(2,L)\geq 3$.
Now items $(i)$-$(iii)$ follow from Lemma~\ref{l:vas_thm}.
Moreover, we see that $r_9(\varepsilon{q})$ and $r_{12}(q)$ are nonadjacent to 2 in $\Gamma(L)$, so they are coprime to $|K|\cdot|\overline{G}/S|$ by item $(iii)$.
Since the set $R_9(\varepsilon{q})$ is a connected component of $\Gamma(L)$ and its elements are coprime to $|K|\cdot|\overline{G}/S|$, we infer that $R_9(\varepsilon{q})$ is a connected component of $\Gamma(S)$.

Take an element $g\in G$ of order $r_9(\varepsilon{q})$. Since $r_9(\varepsilon{q})$ is nonadjacent to each element of $\pi(K)$ in $\Gamma(L)$,
it follows that $C_K(g)=1$. Therefore, $K$ is nilpotent by  
the Thompson theorem~\cite[Theorem~1]{Thompson}.
\end{proof}

In the remainder of this section, we show that $S$ is isomorphic to $L$, which proves the proposition. To do this, we prove that no other groups $S$ satisfying the restrictions from the previous lemma are possible.

\begin{lemma}	
$S$ is not isomorphic to a sporadic simple group nor the Tits group $^2{}F_4(2)'$.	
\end{lemma}
\begin{proof}
According to~\cite[Table~9]{VasVd05}, we see that $t(^2F_4(2)')=3$ and hence $S\not\simeq{}^2F_4(2)$. 
Suppose that $S$ is isomorphic to a sporadic simple group. 
Using~\cite[Table 2]{VasVd05} and the restrictions $t(S)\geq4$ and $t(2,S)\geq3$, we find that $S$ is isomorphic to a group from Table~\ref{t:1}.

%\begin{center}
\renewcommand{\arraystretch}{1.2}
\begin{table}[h!]\caption{Sporadic group $S$ with $t(2,S)\geq 3$ and $t(S)\geq4$}
\begin{tabular}{ | m{0.8cm} | m{6cm}| m{0.8cm} | m{6cm} |}
\hline
$S$ & $\pi(S)$ & $S$ & $\pi(S)$ \\ [0.5ex] \hline\hline
$M_{22}$ &  $\{2,3,5,7,11\}$ & $M_{23}$& $\{2,3,5,7,11,23\}$ \\ \hline
$M_{24}$ & $\{2,3,5,7,11,23\}$ & $J_{1}$& $\{2,3,5,7,11,19\}$ \\ \hline
$J_{4}$ & $\{2,3,5,7,11,23,29,31,37,43\}$ & $Suz$& $\{2,3,5,7,11,13\}$ \\ \hline
$Co_2$ & $\{2,3,5,7,11,23\}$ & $Fi_{23}$& $\{2,3, 5,7,11,13,17,23\}$\\ \hline
$Fi_{24^{\prime}}$ & $\{2,3,5,7,11,13,17,23,29\}$ & $O^{\prime}N$& $\{2,3,5,7,11,19,31\}$\\ \hline
$Ly$ & $\{2,3,5,7,11,31,37,67\} $& $Th$& $\{2,3,5,7,13,19,31\}$ \\ \hline
$B$ & $\{2,3,5,7,11,13,17,19,23,31,47\}$ & $M$ & $\{2,3,5,7,11,13,17,19,23,29,31,$ $41,47,59,71\} $ \\ \hline
\end{tabular}\label{t:1}
\end{table}
%\end{center}

By Lemma~\ref{l:restrictions-on-S},
we get that $r_9(\varepsilon{q})$ and $r_{12}(q)$ 
belong to $\pi(S)$.
It follows from Lemma~\ref{zsigdiv} that $r_9(\varepsilon{q})-1$ is divisible by $9$ and $r_{12}(q)-1$ is divisible by 12. According to \cite{Atlas}, all prime divisors of the orders of sporadic groups do not exceed $71$, so $R_9(\varepsilon{q})\subseteq\{19,37\}$
and $R_{12}(q)\subseteq\{13,37,61\}$. Therefore, $S\in\{J_4, Ly, Th, B, M\}$.
If $S\simeq J_4$ or $S\simeq Ly$, then we find that $R_9(\varepsilon q)=\{37\}$ and $R_{12}(q)=\{37\}$; a contradiction with $r_9(\varepsilon{q})\neq r_{12}(q)$.
Suppose that $S$ is isomorphic to $Th$, $B$, or $M$. 
Then $R_{12}(q)=\{13\}$.  According to \cite{Atlas}, $13$ is adjacent to $3$ in $\Gamma(S)$. On the other hand, Lemma~\ref{l:graph-E6} implies that $r_{12}(q)$
is adjacent only to the primes from $R_{12}(q)\cup R_3(\varepsilon{q})$; a contradiction since 3 divides $p(q^2-1)$.	
\end{proof}	

\begin{lemma}
$S$ is not isomorphic to an alternating group.
\end{lemma}
\begin{proof}
Assume that $S\simeq A_n$, where $n\geq5$. Clearly, each prime less than $n-3$ is adjacent to 2 in $\Gamma(S)$. Since $t(2,S)\geq3$, 
there exists a prime $p$ such that $p-2$ is a prime and $n\in\{p,p+1\}$. Therefore, $\Gamma(S)$ has three connected components: $\pi_1(S)$, $\{p-2\}$, and $\{p\}$. 
It follows from Lemma~\ref{l:vas_thm} that 
$k_9(\varepsilon{q})=r^k$, where $k$ is a positive integer and $r\in\{p-2,p\}$, and $k_{12}(q)=(r+2\tau)^\ell$, where $\ell$ is a positive integer and $\tau\in\{1,-1\}$.
Note that $k_{12}(q)=q^4-q^2+1=(q^2-1)^2+(q^2-1)+1$. By Lemma~\ref{l:nagell}, we find that either $\ell=1$ or $q^2-1=18$. Clearly, $q^2\ne 19$ and hence $q^4-q^2+1=r+2\tau$.
Since $k_9(\varepsilon{q})=\frac{q^6+\varepsilon q^3+1}{(q-\varepsilon1,3)}$, we infer that $q^6\equiv -\varepsilon q^3-1\pmod{r}$ and $q^4\equiv q^2+2\tau-1\pmod{r}$. Now
$$-\varepsilon{q}^3-1\equiv q^4\cdot q^2\equiv q^4+(2\tau-1)q^2\equiv 2\tau q^2+2\tau-1\pmod{r}.$$
Suppose that $\tau=1$. Then $-\varepsilon q^3\equiv 2q^2+2\equiv 2q^4\pmod{r}$
and hence $2q\equiv-\varepsilon1\pmod{r}$. This implies that $16q^4\equiv 4q^2\equiv 1\pmod{r}$. On the other hand, $16q^4\equiv 16q^2+16\equiv 20\pmod{r}$ and hence 
$1\equiv20\pmod{r}$. Then $r=19$ and $r+2\tau=21$; a contradiction since 21 is not a prime. 

Suppose that $\tau=-1$. Then $-\varepsilon{q}^3-1\equiv -2q^2-3\pmod{r}$
and $q^4\equiv q^2-3\pmod{r}$.
Therefore, we see that $$q^6\equiv(-\varepsilon{q}^3)^2\equiv (-2q^2-2)^2\equiv 4q^4+8q^2+4\equiv 4q^2-12+8q^2+4\equiv12q^2-8.$$
Now $-2q^2-3\equiv-\varepsilon{q}^3-1\equiv q^6\pmod{r}$ and hence  
$-2q^2-3\equiv 12q^2-8$. This implies that $14q^2\equiv5\pmod{r}$.
Then $196q^4\equiv25\pmod{r}$ and 
$$196q^4\equiv196q^2-3\cdot196\equiv14\cdot5-588\equiv-518\pmod{r}.$$
Finally, we see that $25\equiv-518\pmod{r}$ and hence $r$ divides $25+518=3\cdot181$. Since $r\in R_9(\varepsilon{q})$, we find that $r\neq3$. Therefore, $r=181$ and $q^4-q^2+1=179$. Then $q^2(q^2-1)=178=2\cdot89$; a contradiction.
\end{proof}

It remains to consider the cases when $S$ is a simple group of Lie type. Simple groups whose Gruenberg--Kegel graph is disconnected have been described in various works. We will use Tables 1a--1c from \cite{Ma02}, as they correct inaccuracies found in earlier papers including \cite{Williams} and \cite{Ko89}.

\begin{lemm}\label{table-2}
If $S$ is a simple group of Lie type such that $s(S)\geq2$, $t(S)\geq4$, and $t(2,S)\geq3$, then $S$ is isomorphic to a group from the first column of Table~{\rm\ref{tab:2}}.
\end{lemm}
\begin{proof}
Values of $t(S)$ and $t(2,S)$ for all types of $S$
are listed in \cite[Tables 4--9]{VasVd05}.
Since $S$ has disconnected Gruenberg--Kegel graph,
it is isomorphic to a group from \cite[Tables 1a--1c]{Ma02}.
By combining information from these tables, we obtain the list of groups for Table~\ref{tab:2}.
\end{proof}

\begin{center}
\renewcommand{\arraystretch}{1.2}
\begin{table}[h!]
\begin{tabular}{ | m{1.5cm} | m{11cm}  | c|}
\hline
$S$ & Conditions & $t(2,S)$\\ \hline
$L_3^\tau(u)$ & $\tau \in \{+,-\}$,  $u$\text{ is even,} \text{ and } $(u-\tau 1)_3=3$  & $4$\\ 
\hline
$L_n^\tau(u)$ &  $n$\text{ is prime}, $n\geq 7$, $\tau \in \{+,-\}$, $u$\text{ is even, and} $(n,u,\tau)\not=(7,2,+)$ & $3$\\ \hline
$L_n^\tau(u)$ &  $n-1$\text{ is prime}, $n\geq12$, $\tau \in \{+,-\}$, $(u-\tau 1)$ \text{ divides } $n$, and either $u${ is even} or $2<(n)_2=(u-\tau 1)_2$ & $3$\\ \hline
$S_{2n}(2)$ &  $n$\text{ is prime}, $n\geq5$ & $3$\\ \hline
$O^+_{2n}(u)$ & $n$\text{ is prime}, $n\geq 5$, $u \in \{2, 5\}$ & $3$\\ \hline
$O^+_{2n}(2)$ & $n-1$\text{ is prime}, $n\geq 6$ & $3$ \\ \hline
$O^-_{2n}(u)$ & $n=2^m\geq4$, $u$\text{ is even}, $(n,u)\neq(4,2)$ & $4$ \\ \hline
$O^-_{2n}(2)$ &  $n=2^m+1$, $m\geq3$ & $3$ \\ \hline 
$O^-_{2p}(3)$ & $7\leq p\neq2^m+1$  & $3$ \\ \hline
$O^-_{2n}(3)$ & $n=2^m+1\neq p$, $m\geq 3$ & $3$ \\\hline
$O^-_{2p}(3)$ & $p=2^m+1$, $m\geq2$ & $3$ \\ \hline
$F_4(u)$ & $u$ \text{is even} & $3$ \\ \hline
$E_6(u)$ & $u$ \text{is even}  & $4$ \\	\hline
$E_6(u)$ & $u$ \text{is odd}  & $3$ \\ \hline
${^2}E_6(u)$ & $u$ \text{is even}  & $4$ \\	\hline
${^2}E_6(u)$ & $u$ \text{is odd}  & $3$ \\ \hline
${^2}G_2(u)$ & $3<u$ \text{is a power of } $3$ & $3$ \\ \hline
${^2}F_4(u)$ & $2>u$ \text{is even} & $4$ \\ \hline
$E_7(u)$ & $u \in \{2, 3\}$ & $5$ \\ \hline
${^2}B_2(u)$ & $2<u$ \text{is even} & $4$\\	\hline
$E_8(u)$ &  & $5$ \\ \hline
\end{tabular}
\end{table}\label{tab:2}
\end{center}

Now we consider each possibility for $S$ from Table~\ref{tab:2} and show that $S\simeq L$.

\begin{lemma}
$S\not\in\{L_3^\tau(u),{}^2B_2(u)\}$, where $\tau \in \{+,-\}$. 
\end{lemma}

\begin{proof}
Assume that ${S\simeq L_3^\tau(u)}$ or ${S \simeq {}^2B_2(u)}$. 
According to \cite[Tables 2, 4]{VasVd11}, we see that $t(S)=4$
and each coclique of size $4$ in $\Gamma(S)$ contains either $3$ if ${S\simeq L_3^\tau(u)}$ or $2$ if $S\simeq{}^2B_2(u)$. By Lemma~\ref{l:restrictions-on-S}, at least $4$ elements of every coclique of size 5 in $\Gamma(L)$ are in $\Gamma(S)$. This implies that $3$ or $2$ lies in every coclique of size 5 in $\Gamma(L)$; a contradiction with Lemma~\ref{l:graph-E6} since $\{2,3\}\subseteq\{p\}\cup R_1(q)\cup R_2(q)$.
\end{proof}

\begin{lemma}
$S \not\simeq L_n^\tau (u)$, where $7 \le n$ is a prime, $\tau \in \{+,-\}$, $u$ is even, and $(n,u)\not=(7,2)$.
\end{lemma}
\begin{proof}
Assume to the contrary. According to~\cite[Table 1a]{Ma02}, the graph $\Gamma(S)$
has exactly two connected components: $\pi_1(S)$ and $R_n(\tau{u})$. It follows from Lemma~\ref{l:restrictions-on-S}(4) that $R_9(\varepsilon q)=R_{n}(\tau u)$.
By \cite[Prop.~3.1]{VasVd05}, we see that $2$ and $r$ are nonadjacent in $\Gamma(S)$
if and only if $r\in R_{n}(\tau u)\cup R_{n-1}(\tau u)$. 
It follows from Lemma~\ref{l:restrictions-on-S}$(v)$
that $R_{12}(q) \subseteq R_{n-1}(\tau u)$. 

Note that $S$ has a maximal torus of order $\frac{u^{n-1}-1}{(n,u-\tau)}$ (see, e.g., \cite[Lemma~1.2]{VasVd05}).
Since $n$ is a prime and $n\geq 7$, the denominator is not divisible by 3 and primes from $R_{n-1}(\tau u)$. 
Since $n-1$ is even, $u^{n-1}-1$ is divisible by 3. It follows that $3$ is adjacent to each prime in $R_{12}(q)\subseteq R_{n-1}(\tau u)$ in $\Gamma(S)$; a contradiction with Lemma~\ref{l:graph-E6}.
\end{proof}
\begin{lemma}
$S \not\simeq L_n^\tau (u)$, where $n-1$ is prime, $n\geq8$, $\tau\in \{+,-\}$, $(u-\tau 1)$ divides $n$, and either $u$ is even or $2<(n)_2=(u-\tau 1)_2$.
\end{lemma}

\begin{proof}
Assume to the contrary. According to~\cite[Table 1a]{Ma02}, the graph $\Gamma(S)$
has exactly two connected components: $\pi_1(S)$ and $R_{n-1}(\tau{u})$. It follows from Lemma~\ref{l:restrictions-on-S}(4) that $R_9(\varepsilon q)=R_{n-1}(\tau u)$.
Using the same lemma and \cite[Prop.~3.1, 4.1, and 4.2]{VasVd05}, we infer that $R_{12}(q)\subseteq R_{n}(\tau u)$.

Let $(u,\tau) \not = (2,-), (3,-)$. 
Suppose that $u+\tau1=2^w$ for an integer $w\geq0$.
Then $w\geq2$ and hence $u-\tau1=2^w-\tau2$ is not divisible by 4;
a contradiction with the inequality $(u-\tau 1)_2>2$.
Therefore, there exists an odd prime $r \in R_2(\tau u)$. 
Note that $S$ has a maximal torus of order $\frac{u^n-(\tau1)^n}{(u-\tau1)(n,u-\tau1)}=\frac{u^n-1}{(u-\tau1)^2}$.
Clearly, the denominator $(u-\tau1)^2$ is not divisible by $r$ and primes from $R_{n}(\tau u)$.
Since $u^n-1$ is divisible by $r$,
we infer that $r$ is adjacent to each prime in $R_{12}(q)\subseteq R_n(\tau u)$. It follows from Lemma~\ref{l:graph-E6} that 
$r\in R_{12}(q)\cup R_3(\varepsilon{q})$.
By~\cite[Prop.~2.1,~2.2]{VasVd05} (or \cite[Corollary~3]{Buturlakin08}), $r$ is adjacent to each prime in $\pi_1(S)$, which implies $t(r,S)=2$. 
On the other hand, the set $\{r, r_4(q), r_8(q), r_9(\varepsilon{q})\}$
is a coclique in $\Gamma(L)$, so $t(r,S)\geq 3$ by Lemma~\ref{l:restrictions-on-S}(2); a contradiction.

Let $u \in \{2, 3\}$ and $\tau=-$. Note that $3$ does not divide 8 and
$(4)_2\neq (8)_2$, so we can assume that $n\neq8$ and hence $n\geq12$.
Take $s\in R_{12}(q)\subseteq R_n(-u)$.
Then $s-1$ is divisible by 12, so $s\geq13$.
According to \cite[Table~2]{VasVd11}, we see that $t(S)\geq 6$ and 
$$\rho:=\{s, 
r_{n-1}(-u), r_{n-2}(-u), r_{n-3}(-u), r_{n-4}(-u), 
r_{n-5}(-u)\}$$ is a coclique in $\Gamma(S)$.
Since $t(G)=5$, there exists $r\in\rho$ that divides
$|K|\cdot|\overline{G}/S|$. Lemma~\ref{l:restrictions-on-S}$(ii)$ implies that $s$ is coprime to $|K|\cdot|\overline{G}/S|$ and hence $s\neq r$.
Since $u\leq 3$, we see that $|\overline{G}/S|$ divides 8, so 
$r$ is coprime to $|\overline{G}/S|$ and divides 
$|K|$. 

We claim that $rs\in\omega(G)$. Assume to the contrary that $rs\not\in\omega(G)$. Then $sr$
does not belong to spectra of subgroups of $G$ and factors of $G$. Therefore, we can assume that $K$ is an elementary abelian $r$-group. Applying Lemma~\ref{semid},
we may assume that $G=K\rtimes S$. Since $s$ is coprime to $6u(u+1)$, Lemmas~\ref{l:3.5} and~\ref{l:3.8} imply that $rs\in\omega(K\rtimes S)$; a contradiction.
Therefore, we have $rs\in\omega(G)$. It follows from
Lemma~\ref{l:graph-E6} that $r\in R_{12}(q)\cup R_3(\varepsilon{q})$.
We know that $\pi(K)\cap R_{12}(q)=\varnothing$,
so $r\in R_{3}(q)$. Consider arbitrary primes $s_1\in R_4(q)$
and $s_2\in R_{5}(q)$. Since $\{r,s_1,s_2\}$ is a coclique in $\Gamma(S)$ and $r\in\pi(K)$,
we infer that $s_1s_2$ is coprime to $|K|\cdot|\overline{G}/S|$. Clearly, $s_1,s_2\not\in\pi(6u(u+1))$. Since $s_1$ is not adjacent to $r_9(\varepsilon{q})$,
it follows that $s_1\not\in R_{n-1}(-u)$. Therefore, $s_1$ divides the order of a proper parabolic subgroup by Lemma~\ref{l:3.8}. 
Arguing as above,
we find that $rs_1\in\omega(G)$; a contradiction since $r$ and $s_1$ are nonadjacent in $\Gamma(L)$.
\end{proof}

\begin{lemma}
$S \not\simeq O^-_{2n}(u)$, where $n=2^m\ge 4$, $u$ is even, $(n,u)\ne(4,2)$ or $n=2^m+1,m\ge3$ and $u=2$.
\end{lemma}
\begin{proof}
Assume to the contrary that $S\simeq O^-_{2n}(u)$ with restrictions on $n$ and $u$ as in the hypothesis of the lemma. 
Since $R_9(\varepsilon q)$ is a connected component in $\Gamma(G)$, we infer that $R_9(\varepsilon q)=R_{2n}(u)$ when $n=2^m$ or $R_9(\varepsilon q)=R_{2n-2}(u)$ when $n=2^m+1$ according to~\cite[Table 1a]{Ma02}.
By~\cite[Prop.~3.1]{VasVd05}, 
we have that $r$ is nonadjacent to 2 in $\Gamma(S)$, then 
$e(r,u,)\in\{n-1, 2n-2, 2n\}$ if $n=2^m$
and $e(r,u,)\in\{2n-2, 2n\}$ if $n=2^m+1$.
Since $r_{12}(q)$ is nonadjacent to 2 in $\Gamma(G)$,
we infer that $R_{12}(q) \subseteq R_{2n-2}(u)\cup R_{n-1}(u)$ or $R_{12}(q) \subseteq R_{2n}(u)$, depending on the parity of $n$.

If $n=2^m+1$, then $u=2$. Note that $S$ includes a maximal torus
of order $u^n+1$ and hence $3$ is adjacent to each prime from $R_{2n}(u)$ in $\Gamma(S)$. Therefore, we get that $3$ is adjacent to $r_{12}(q)$ in $\Gamma(L)$; a contradiction.

Suppose that $n=2^m$. Note that $S$ includes maximal tori of order 
$(u^{n-1}-1)(u+1)$ and $(u^{n-1}+1)(u-1)$ (see, e.g., \cite[Lemma~1.2]{VasVd05}). Since $n$ is even, we see that both numbers are divisible by $u^2-1$. This implies that $3$ is adjacent to each $r_{n-1}(u)$ and $r_{2n-2}(u)$. Therefore, we get that $3$ is adjacent to $r_{12}(q)$ in $\Gamma(L)$; a contradiction.
\end{proof}

\begin{lemma}
$S \not\simeq O^-_{2n}(3)$, where 
either $n$ is a prime and $n\neq 2^m+1$
or $n=2^m+1\geq 5$ and $n$ is not a prime.
\end{lemma}
\begin{proof}
Assume to the contrary that $S\simeq O^-_{2n}(3)$,
where $n$ is as in the hypothesis of the lemma.
By~\cite[Prop.~4.4]{VasVd05}, 
we see that if $r_i(3)$ is nonadjacent to 2 in $\Gamma(S)$, then $i\in\{2n-2,2n\}$. Moreover,
we find that $\{2, r_{2n-2}(3), r_{2n}(3)\}$ is a coclique in $\Gamma(S)$ according to \cite[Table 6]{VasVd05}.  
Using~\cite[Table 1a]{Ma02}, we get that $s(S)=2$
and $R_i(3)$ is the connected component of $\Gamma(S)$ not containing 2, where $i=2n$ if $n$ is a prime and $n\neq2^m+1$, while $i=2n-2$ if $n=2^m+1$ and $n$ is not a prime. It follows from Lemma~\ref{l:restrictions-on-S} that $R_9(\varepsilon{q})=R_i(3)$ and $R_{12}(q)$ is a subset of $R_{2n-2}(3)$ or $R_{2n}(3)$, respectively.

Now we prove that $K=1$. Suppose that there exists $r\in\pi(K)$. To arrive at a contradiction, we show that there exists $s\in\pi(S)$ such that
$rs\in\omega(G)\setminus\omega(L)$.
We can assume that $K$ is an elementary abelian $r$-group.
By Lemma~\ref{Unisingular}, we see that $S$ is unisingular,
so $3r_9(\varepsilon{q})\in\omega(G)\setminus\omega(L)$ if $r=3$. Therefore, $r\neq3$.

First, assume that $n=2^m+1$ and $n$ is not a prime.
In this case, $R_{2n-2}(3)=R_9(\varepsilon{q})$
and hence $r\not\in R_{2n-2}(3)$ by Lemma~\ref{l:restrictions-on-S}.
Take any $s\in R_{2n-2}(3)$. By Lemma~\ref{l:3.8}, the prime $s$ divides the order of a proper parabolic subgroup of $S$. Since $s\neq 2,3$, Lemma~\ref{l:3.5} implies that
$rs\in\omega(G)$. We know that $R_{2n-2}(3)$ is a connected component of $\Gamma(G)$, so $r\in R_{2n-2}(3)$; a contradiction. 

Let now $n$ be a prime and $n\neq2^m+1$. 
In this case, $R_{2n}(3)=R_9(\varepsilon{q})$
and hence $r\not\in R_{2n}(3)$ by Lemma~\ref{l:restrictions-on-S}.
If $r\not\in R_{2n-2}(3)$, then as in the previous case
$rs\in\omega(G)$ for any $s\in R_{2n-2}(3)$. We know 
that $R_{12}(q)\subseteq R_{2n-2}(3)$ and $R_{12}(q)\cap\pi(K)=\varnothing$. Therefore, $r$ is adjacent to every element of $R_{2n-2}(3)\setminus\{r\}$
and hence $r\in R_3(\varepsilon{q})$. 
Note that $\{r, r_4(\varepsilon{q}), r_5(\varepsilon{q})\}$ is a coclique in $\Gamma(L)$.
Lemma~\ref{l:restrictions-on-S} implies that $r_4(\varepsilon{q})$ and $r_5(\varepsilon{q})$ belong to $\pi(S)$. Clearly, both numbers are not equal to 3,
so at least one of them divides the order of a proper parabolic subgroup of $S$. By Lemma~\ref{l:3.5},
we infer that $rr_5(\varepsilon{q})\in\omega(G)\setminus\omega(L)$
or $rr_4(\varepsilon{q})\in\omega(G)\setminus\omega(L)$; a contradiction.

Thus, we get that $|K|=1$. Note that $\Aut(S)/S$ is a $2$-group (see, e.g., \cite{Atlas}). By \cite[Table~2]{VasVd11}, each coclique of the greatest size in $\Gamma(S)$ consists of odd primes, so we obtain $5=t(G)=t(S)$. According to \cite[Table~2]{VasVd11},
we see that $t(S)=4$ if $n=5$ and $t(S)>5$ if $n\geq7$,
so $t(S)\neq5$; a contradiction. 
\end{proof}

%\begin{lemma}	
%$S\not\simeq {}^2B_2(u)$.	
%\end{lemma}
%\begin{proof}
%Suppose that ${S\simeq {}^2B_2(u)}$. We have $t(S)=4$ and vertex $2$ is contained in every coclique of a maximal size. Consider a coclique $\Theta$ of $\Gamma(G)$ of maximal size. By \cite[Table 4]{VasVd11}, we see that $|\Theta|=5$. It means that vertex $2$ lies in every coclique of a maximal size of $\Gamma(G)$; a contradction.
%\end{proof}

\begin{lemma}
$S$ is not isomorphic to $E_7(u)$, where $u\in\{2,3\}$.
\end{lemma}
\begin{proof}
Assume that $S\simeq E_7(2)$.
According to \cite[Table 1b]{Ma02}, we see that $s(S)=3$ and 
the connected component of $\Gamma(S)$ containing 2 is 
$\{2, 3, 5, 7, 11, 13, 17, 19, 31, 43\}$, while two remaining connected components
are $\{73\}$ and $\{127\}$. 
By \cite[Prop.~3.2]{VasVd05}, we see that $2$ is nonadjacent to $r_i(2)$ in $\Gamma(S)$ if and only if
$i\in\{7,9,14,18\}$. It is easy to see that 
$R_7(2)=\{127\}$, $R_9(2)=\{73\}$, $R_{14}(2)=\{43\}$,
and $R_{18}(2)=\{19\}$. Therefore, $R_{12}(q)$ is one of these sets. On the other hand, we know that each prime $r_{12}(q)$ is congruent to 1 modulo 12, so
$R_{12}(q)=\{73\}$. Therefore, there exists an integer $k$ such that $q^4-q^2+1=k_{12}(q)=73^k$. 
Note that $(q^2)^2>q^4-q^2+1>(q^2-1)^2$ and hence $q^4-q^2+1$ is not a square.
It follows that $k$ is odd and hence either $73^k \equiv 2 \pmod{5}$ or $73^k \equiv 3 \pmod{5}$. Then $q\equiv2\pmod 5$ or $q\equiv3\pmod 5$, so $5 \in R_4(q)$. 
Suppose that $r_3(\varepsilon{q})$ does not divide $|K|\cdot|\overline{G}/S|$.
Then $r_3(\varepsilon{q})$ belongs to $\pi(S)$ and is adjacent to $73$ in $\Gamma(S)$; a contradiction since $\{73\}$ is a connected component in $\Gamma(S)$.
Therefore, $r_3(\varepsilon{q})$ divides $|K||\overline{G}/S|$.
Since $r_3(\varepsilon{q})$, $r_4(q)$, and $r_8(q)$ form a coclique in $\Gamma(G)$, Lemma~\ref{l:restrictions-on-S} implies that $r_8(q)$ divides $|S|$. Since $r_8(q)$
is congruent to 1 modulo 8, we get that $R_8(q)=\{17\}$.
On the other hand, there is a maximal torus of order 
$(2^4+1)(2^2+1)(2-1)=17\cdot 5$ in $E_7(2)$ (see, e.g., 
\cite[Lemma~1.3]{VasVd05}), so $r_4(q)$ and $r_8(q)$ are adjacent in $\Gamma(G)$; a contradiction.

Assume that $S\simeq E_7(3)$. According to \cite[Table 1b]{Ma02}, 
we see that $\{757\}$ and $\{1093\}$ are two connected components in $\Gamma(S)$ and $s(S)=3$. By \cite[Prop.~4.5]{VasVd05}, we get that $2$ is nonadjacent only to $757$ and $1093$ in $\Gamma(S)$.
Therefore, each $r_{12}(q)$ belongs to $\{757,1093\}$. On the other hand, each $r_9(\varepsilon{q})$ belongs to this set.
Since $1093-1$ is not divisible by 9, we find that
$R_9(\varepsilon{q})=\{757\}$ and
$R_{12}(q)=\{1093\}$. Therefore, there exists an integer $k$ such that $q^4-q^2+1=k_{12}(q)=1093^k$.
Since $3=t(2,S)\geq t(2,L)$, we infer that $q$ is odd. Then $q^2-1$ is divisible by 8 and hence 
$q^4-q^2+1=q^2(q^2-1)+1\equiv 1\pmod8$.
On the other hand, it is true that $1093^k\equiv 5^k\pmod8$. Therefore, we conclude that $k$ is even.
Since $(q^2)^2>q^4-q^2+1>(q^2-1)^2$, we arrive at a contradiction. 
\end{proof}

\begin{lemma}	
$S$ is not isomorphic to $F_4(u)$, where $u$ is even, ${}^2F_4(u)$, or ${}^2G_2(u)$.
\end{lemma}
\begin{proof}
Assume to the contrary. Using \cite[Table~1b]{Ma02}, we see that $s(S)=3$.
Denote the connected components of $\Gamma(S)$ by $\pi_1(S)$, $\pi_2(S)$, and $\pi_3(S)$.
We can assume that $R_9(\varepsilon{q})=\pi_2(S)$.
By Lemma~\ref{l:restrictions-on-S}, elements of $R_{12}(q)$
are coprime to $|K|\cdot|\overline{G}/S|$ and nonadjacent to 2 in $\Gamma(S)$.
Now we prove that $R_{12}(q)\subseteq\pi_3(S)$.
If $S\simeq F_4(u)$ or $S\simeq{}^2G_2(u)$, then 2 is nonadjacent only to primes from $\pi_2(S)$ and $\pi_3(S)$ in $\Gamma(S)$ by \cite[Prop. 3.2(2) and Prop 4.5(8)]{VasVd05}, so $R_{12}(u)$ is a subset of $\pi_3(S)$ since $\pi_2(S)$ equals $R_9(\varepsilon{q})$.
If $S\simeq{}^2F_4(u)$, then \cite[Prop. 3.3(3)]{VasVd05} implies that 2 is nonadjacent only to primes from $\pi_2(S)$, $\pi_3(S)$, $\pi(u+1)\setminus\{3\}$, and 
$\pi(u^2-u+1)$. According to Lemmas~\ref{graph2F4} and~\ref{l:graph-E6}, all elements of $\pi(u+1)\setminus\{3\}$, and $\pi(u^2-u+1)$ are adjacent to 3 in $\Gamma(S)$ while elements of $R_{12}(q)$ are nonadjacent to 3 in $\Gamma(L)$. Therefore, $R_{12}(q)\subseteq \pi_3(S)$, as claimed.

Suppose that a prime $r\!\notin\!\{2,3\}$ divides $|\overline{G}/S|$. 
Then $\overline{G}$ has an element of order $r$ which induces a field automorphism on $S$.
It follows from \cite[Theorem 5]{Lu99} that $\Gamma(\overline{G})$ is connected; we arrive at a contradiction since $R_9(\varepsilon{q})$ and 2 must lie in distinct connected components in $\Gamma(\overline{G})$. Therefore, we get that $\overline{G}/S$ is a $\{2,3\}$-group.

We now show that $r_3(\varepsilon{q})$ or $r_6(\varepsilon{q})$
belongs to $\pi(K)$. Assume to the contrary that
$r_3(\varepsilon{q})r_6(\varepsilon{q})$ is coprime to $|K|$.
Since $R_{12}(q)\subseteq\pi_3(S)$ and $r_3(\varepsilon{q})$ is adjacent to $r_{12}(q)$ in $\Gamma(S)$, we get that $r_3(\varepsilon{q})\in\pi_3(S)$.
Similarly, since $r_3(\varepsilon{q})$ is adjacent to $r_6(\varepsilon{q})$ in $\Gamma(S)$, we infer that $r_6(\varepsilon{q})\in\pi_3(S)$. This implies that $r_6(\varepsilon{q})$ is adjacent to $r_{12}(q)$ in $\Gamma(S)$; a contradiction. 
Therefore, there exists $r\in\{r_3(\varepsilon{q}),r_6(\varepsilon{q})\}$ such that $r\in\pi(K)$.

By Lemma~\ref{l:vas_thm}, we get that $r_5(\varepsilon{q})$ and $r_8(\varepsilon{q})$ are coprime to $|K|\cdot|\overline{G}/S|$, so $R_5(\varepsilon{q})\cup R_6(\varepsilon{q})\subseteq\pi_1(S)$.

Assume that $S\simeq F_4(u)$. It follows from Lemma~\ref{graphF4} that
$$R_5(\varepsilon{q})\cup R_8(q)\subseteq R_1(u)\cup R_2(u)\cup R_3(u)\cup R_4(u)\cup R_6(u).$$
Since $r_5(\varepsilon{q})$ and $r_8(q)$ are nonadjacent in $\Gamma(L)$,
there exists $s\in R_5(\varepsilon{q})\cup R_8(q)$ such that $s\in R_i(u)$
with $i\neq6$. It follows from \cite{Shinoda} that Sylow $s$-subgroups of $S$ are noncyclic.
Therefore, $s$ and $r$ are adjacent in $\Gamma(G)$ by Lemma~\ref{l:noncyclic}; a contradiction with Lemma~\ref{l:graph-E6}.

Assume that $S\simeq{}^2F_4(u)$, where $u\geq 8$. Then 
$$R_5(\varepsilon{q})\cup R_8(q)\subseteq\pi(u^2-u+1)\cup\pi(u^2+1)\cup\pi(u+1)\cup\pi(u-1).$$
Since $r_5(\varepsilon{q})$ and $r_8(\varepsilon{q})$ are nonadjacent in $\Gamma(L)$,
there exists $s\in R_5(\varepsilon{q})\cup R_8(q)$ such that $s\not\in\pi(u^2-u+1)$. It follows from \cite[Prop. 1.3]{Malle} that Sylow $s$-subgroups of $S$ are noncyclic.
Therefore, $s$ and $r$ are adjacent in $\Gamma(G)$ by Lemma~\ref{l:noncyclic}; a contradiction with Lemma~\ref{l:graph-E6}.

Finally, we assume that $S\simeq{}^2G_2(u)$, where $u\geq 27$. Then 
$$R_5(\varepsilon{q})\cup R_6(\varepsilon{q})\subseteq\pi(u-1)\cup\pi(u+1).$$
there exists $s\in R_5(\varepsilon{q})\cup R_8(q)$ such that $s$
divides $u-1$. By \cite[Theorem C]{Kl88}, $S$ includes a subgroup isomorphic to $L_2(u)$.
It is well-known that $L_2(u)$ includes a Frobenius group of order $u(u-1)/2$.
It follows from Lemma~\ref{l:3.6}, that the preimage of $L_2(u)$ in $G$ has an element of order $rs$; a contradiction with Lemma~\ref{l:graph-E6}.
\end{proof}

\begin{lemma}	
$S\not\in \{S_{2n}(2),O^+_{2n}(2),O^+_{2n}(5), O^+_{2n+2}(2)\}$, where $n\ge 5$ is a prime.
\end{lemma}
\begin{proof}
Assume to the contrary. We will use some orders of maximal tori of $S$ which can be found, e.g., in~\cite[Lemma~1.2]{VasVd05}.

Assume that $S\simeq S_{2n}(2)$, where $n\ge 5$ is a prime. 
By~\cite[Prop.~3.1(3) and Table 4]{VasVd05}, 
we find that if $r_i(2)$ is nonadjacent to 2 in $\Gamma(S)$, then $i\in\{n,2n\}$ and, moreover, $\{2,r_n(2),r_{2n}(2)\}$ is a coclique in $\Gamma(S)$. 
Using Lemma~\ref{l:restrictions-on-S}$(iv)$ and \cite[Table 1a]{Ma02}, we infer that $R_9(\varepsilon q)=R_{n}(2)$. 
It follows from Lemma~\ref{l:restrictions-on-S}$(v)$ that $R_{12}(q)\subseteq R_{2n}(2)$. Since $n$ is odd and $S$ includes a maximal torus of order $2^n+1$, we infer that 3 is adjacent to $r_{12}(q)$ in $\Gamma(S)$; a contradiction with Lemma~\ref{l:graph-E6}.

Assume that $S\simeq O^+_{2n}(u)$, where $n\ge 5$ is a prime and $u\in\{2,5\}$. Using \cite[Prop.~3.1 and 4.4]{VasVd05} and \cite[Table 1a]{Ma02}, we get that $R_9(\varepsilon q)=R_{n}(u)$ and
$R_{12}(q)\subseteq R_{2n-2}(u)$. Since $S$ includes a maximal torus of order $\frac{1}{(4,u^n-1)}(u^{n-1}+1)(u+1)$, we infer that 3 is adjacent to $r_{12}(q)$ in $\Gamma(S)$; a contradiction with Lemma~\ref{l:graph-E6}.

Assume that $S\simeq O^+_{2n+2}(2)$, where $n\ge 5$ is a prime.
Using \cite[Prop. 3.1]{VasVd05} and \cite[Table 1a]{Ma02}, we get that $R_9(\varepsilon q)=R_{n}(u)$ and
$R_{12}(q)\subseteq R_{2n}(u)$.
Since $S$ includes a maximal torus of order $(2^n+1)(2+1)$, we infer that 3 is adjacent to $r_{12}(q)$ in $\Gamma(S)$; a contradiction with Lemma~\ref{l:graph-E6}.
\end{proof}

\begin{lemm}
$S$ is not isomorphic to $E_8(u)$.
\end{lemm}
\begin{proof}
Assume that $S\simeq E_8(u)$.
According to \cite[Tables 1c]{Ma02}, we see that $s(E_8(u))\geq4$ and
connected components of $\Gamma(S)$ not containing 2 are $R_{20}(u)$ if $u\equiv 0,1,4\pmod{5}$, $R_{15}(u)$,
$R_{30}(u)$, and $R_{24}(u)$.

By \cite[Theorem~2.5.12]{GoLySo98}, we get that $\overline{G}/S$ is cyclic.
Suppose that a prime $r\!\notin\!\{2,3,5\}$ divides $|\overline{G}/S|$. 
Then $G$ has an element $g$ of order $r$ which induces a field automorphism on $S$.
Now we see that $C_S(g)=E_8(u^{1/r})$. Using Lemma~\ref{calc}, it is easy to see that $\Gamma(G)$ is connected, see also \cite{Lu99,Lu02}.
It follows that $r_i(\varepsilon q)\not\in\pi(\overline{G}/S)$ for $i\in\{3,6\}$. 

Now we prove that $v\not\in\pi(K)$. Assume to the contrary that $v\in\pi(K)$.
By Lemma~\ref{l:vas_thm}, we infer that $v\not\in R_9(\varepsilon{q})$. We claim that $vr_9(\varepsilon{q})\in\omega(G)$. Since $K$ is nilpotent, we can assume that $K$ is an elementary abelian $v$-group. According to Lemma~\ref{Unisingular}, $S$ is unisingular and hence $vr_9(\varepsilon{q})\in\omega(G)$; a contradiction. 

Now we prove that $r_3(\varepsilon{q})$ and $r_6(\varepsilon{q})$ do not belong to $\pi(K)$.
Assume to the contrary that $r\in\pi(K)$, where $r\in\{r_3(\varepsilon{q}),r_6(\varepsilon{q})\}$. 
Using Lemma~\ref{l:graph-E6}, we see that 
there exist primes $p_1$, $p_2$, $p_3$, $p_4$ such that $\{r, p_1,p_2,p_3,p_4\}$ is a coclique of size 5 in $\Gamma(L)$.

Suppose that $p_1$, $p_2$, $p_3$ and $p_4$ do not belong to $\pi_1(S)\setminus R_{20}(u)$. Since these primes are pairwise nonadjacent in $\Gamma(S)$, numbers $e(p_i,u)$ are distinct for $1\leq i\leq 4$ and hence some $p_i$ belongs to $R_{24}(u)$.
We claim that $r$ is adjacent to each element of $R_{24}(u)$. To prove this, we can assume that $K$ is an elementary abelian $r$-group and $G$ is a semidirect product of $K$ and $S$. 
Using \cite[Table 5.1]{LiSaSe92}, we see that $S$ includes a maximal subgroup of maximal rank isomorphic to ${}^3D_4(q^2).6$. Applying Lemma~\ref{l:r24} to a subgroup ${}^3D_4(q^2)$ of $S$, we get that each $r_{24}(q)$ is adjacent to $r$ in $\Gamma(G)$.
This contradicts to the fact that $p_i$ and $r$ are nonadjacent in $\Gamma(L)$.

Suppose now that there exists $i\in\{1,2,3,4\}$ such that $s=p_i$ is in $\pi_1(S)\setminus R_{20}(u)$. If $s=v$, then Sylow $s$-subgroups are noncyclic, the same is true if
$s\in R_i(u)$ with $i\not\in\{7,9,14,18\}$ according to~\cite[Table IV]{DerizFak91}.
Therefore, $r$ and $s$ are adjacent in $\Gamma(G)$ by Lemma~\ref{l:noncyclic}; a contradiction.
Let now $s\in R_i(u)$, where $i\in\{7, 9, 14, 18\}$. 
Then $r$ divides the order of a maximal parabolic subgroup $P$ corresponding to subdiagram 
of type $E_7$ of the Dynkin diagram of type $E_8$. Take the unipotent radical $U$ of $P$ and an element $g$ of $P$ with order $r$. Then $\langle g\rangle$ normalizes $U$ and
$[U, g]\neq 1$ by \cite[13.2]{GorLy83}. Since $r-1$ is divisible by 7 or 9, it follows
that $r$ cannot be a Fermat prime; therefore, Lemma~\ref{l:3.6} yields $rs\in\omega(L)$; a contradiction.

Therefore, we get that $(r_3(\varepsilon{q})r_6(\varepsilon{q}),|K|)=1$.
Since $r_{12}(q)$ is nonadjacent to 2 in $\Gamma(L)$,
it follows that $e(r_{12}(q),u)\in\{15,30,24,20\}$. On the other hand, $r_3(\varepsilon{q})$ is adjacent to $r_{12}(q)$ in $\Gamma(L)$ and coprime to $|\overline{G}/S|$. Since $r_3(\varepsilon{q})\neq5$, we find that 
$e(r_{3}(\varepsilon{q}),u)=e(r_{12}(q),u)$. Finally, we know that 
$r_{6}(\varepsilon{q})$ is adjacent to $r_{3}(\varepsilon{q})$ in $\Gamma(L)$
and hence $e(r_{6}(\varepsilon{q}),u)=e(r_{3}(\varepsilon{q}),u)=e(r_{12}(q),u)$.
Then $r_{6}(\varepsilon{q})$ and $r_{12}(q)$ are adjacent in $\Gamma(S)$; a contradiction.
\end{proof}

\begin{lemm}\label{l:v=p}
If $S\simeq E_6^\tau(u)$, where $u$ is a power of a prime $v$,
then $v=p$.
\end{lemm}
\begin{proof}
Assume to the contrary that $S\simeq E_6^\tau(u)$, where $u$ is a power of a prime $v$ and $v\neq p$. Suppose that $p=2$. Lemma~\ref{l:graph-E6} implies that $t(2,L)=4$ and hence $t(2,S)\geq4$. It follows that $v=2$; a contradiction.
Therefore, we can assume that $p$ is odd.

It follows from Lemmas~\ref{l:graph-E6} and~\ref{l:restrictions-on-S} that $R_9(\varepsilon{q})=R_9(\tau{u})$ and
either $R_{12}(q)\subseteq R_{12}(u)$ or $u$ is even and
$R_{12}(q)\subseteq R_{8}(u)$.

By \cite[Theorem~5]{Lu99}, we find that if a prime $r$ divides $|\overline{G}/S|$, then $r=3$ if $\tau=+$ and $r\in\{2,3\}$ if $\tau=-$.

Suppose that $r$ is a prime and $t(r,L)=5$. We prove that $r$ is coprime to
$|K|\cdot|\overline{G}/S|$. Clearly, $r>3$ and hence $r\not\in\pi(\overline{G}/S)$.
Assume that $r\in\pi(K)$. Consider other four distinct primes $s_1,s_2,s_3,s_4$
from a coclique of size 5 containing $r$. Then the product $s_1s_2s_3s_4$ is coprime to 
$|K|\cdot|\overline{G}/S|$ and hence $t(s_i,S)\geq4$.
Since $t(v, S)=3$ if $v$ is odd, we find that $s_i\neq v$ for each $i$.
Clearly, $e(s_i,\tau u)\neq e(s_j,\tau u)$ if $i\neq j$. Therefore, we see that
there exists $i$ such that $e(s_i,\tau{u})\in\{1,2,3,4,6,12\}$.
If $e(s_i,\tau{u})=12$, then $rs_i\in\omega(G)$ by Lemma~\ref{l:r24}.
If $e(s_i,\tau{u})\in\{1,2,3,4,6\}$, then a Sylow $s_i$-subgroup in $S$ is noncyclic according to \cite[Table II]{DerizFak91} and hence $rs_i\in\omega(G)$ by Lemma~\ref{l:noncyclic}. In any case, we find that $rs_i\in\omega(G)$; a contradiction.

Therefore, for every $r$ with $t(r,L)=5$ it is true that  $t(r,S)=5$.
Suppose that $r_{12}(q)\in R_8(u)$. Since $r_{12}(q)$ and $r_3(\varepsilon{q})$ are adjacent in $\Gamma(S)$, we see that $e(r_3(\varepsilon{q}),\tau{u})\in\{1,2,8\}$ by Lemma~\ref{l:graph-E6}.
Using that $t(r_3(\varepsilon{q}),S)=5$, we infer that $R_3(\varepsilon{q})\subseteq R_8(u)$. We know that $r_3(\varepsilon{q})$ and $r_6(\varepsilon{q})$ are adjacent in $\Gamma(S)$, so similar arguments show that $r_6(\varepsilon{q})\in R_8(u)$.
Then $r_{6}(\varepsilon{q})$ is adjacent to $r_{12}(q)$ in $\Gamma(S)$; a contradiction. Thus, we get that $R_{12}(q)\subseteq R_{12}(u)$.
Then $e(r_3(\varepsilon{q}), \tau{u})\in\{3,12\}$.
If there exists $r_3(\varepsilon{q})$ such that $r_3(\varepsilon{q})\in R_{12}(u)$, 
then $e(r_6(\varepsilon{q}),\tau{u})\in\{3,12\}$ and hence 
$r_{6}(\varepsilon{q})$ is adjacent to $r_{12}(q)$ in $\Gamma(S)$; a contradiction.
So $R_3(\varepsilon{q})\subseteq R_{3}(\tau{u})$.  Since $r_6(\varepsilon{q})$ is adjacent to $r_3(\varepsilon{q})$ and nonadjacent to $r_{12}(q)$ in $\Gamma(S)$,
we infer that $R_6(\varepsilon{q})\subseteq R_6(\tau{u})$.
Similarly, since $r_4(q)$ is adjacent to $r_6(\varepsilon{q})$ and nonadjacent to $r_{3}(\varepsilon{q})$ in $\Gamma(S)$, we infer that $R_4(q)\subseteq R_4(u)$.

Suppose that $p\neq3$. Then $p\geq 5$ and hence $p$ does not divide $|\overline{G}|$.
Note that $S$ includes a subgroup isomorphic to $F_4(u)$ which is the centralizer in $S$ of a graph automorphism of order $2$ by~\cite[4.9.2]{GoLySo98}, while $F_4(u)$ includes a subgroup  isomorphic to ${^3}D_4(u)$ by~\cite[Table~5.1]{LiSaSe92}.
It follows from Lemma~\ref{l:r24} that $r_{12}(q)$ is adjacent to any element of $\pi(K)\setminus\{r_{12}(q), v\}$ in $\Gamma(G)$. 
This implies that $p\not\in\pi(K)$, so $p\in\pi(S)$ and $t(p,S)\geq t(p,L)=4$.
Using Lemma~\ref{l:graph-E6}, we get that $e(p,\tau{u})>2$. If $p\in R_4(u)$, then $p$ is nonadjacent to $r_3(\varepsilon{q})$ and if $p\in R_3(\varepsilon{u})$, then 
$p$ is nonadjacent to $r_4(q)$.
Since $r_6(\varepsilon{q})$ is nonadjacent to $r_5(\varepsilon{q})$ and 
$p$ is adjacent to $r_5(\varepsilon{q})$, we infer that $p\not\in R_6(\tau{u})$.
Therefore, $p\in R_5(\tau{u})$ or $p\in R_8(u)$. In this case, $p$ is nonadjacent to $r_6(\varepsilon{q})$ in $\Gamma(S)$ and hence in $\Gamma(G)$; a contradiction.

It remains to consider the case $p=3$. Since $v\neq p$,
we find that $e(3,\tau{u})\in\{1,2\}$. We know that $p$ is nonadjacent to $r_8(q)$ in $\Gamma(S)$
and hence $e(r_8(q),\tau{u})\in\{9,12\}$ by Lemma~\ref{l:graph-E6}; which is impossible since $r_8(q)$ is nonadjacent to both $r_9(\varepsilon{q})$ and $r_{12}(q)$ in $\Gamma(G)$.
\end{proof}

\begin{lemm}
If $S\simeq E_6^{\tau}(u)$, where $u$ is a power of $p$, then $u=q$ and $\tau = \varepsilon$.
\end{lemm}	
\begin{proof}
Assume that $S\simeq E_6^{\tau}(u)$, where $u=p^l$. Consider arbitrary $r=r_{12k}(p)\in R_{12k}(p)\subseteq R_{12}(q)$. Then $r$ divides $q^{12}-1$ and cannot divide $q^a-1$ with $0<a<12$, so $r\in R_{12}(q)$. According to \cite[Table 1a]{Ma02}, we see that
$s(S)=s(L)=2$ while $R_{9}(\varepsilon{q})$ and $R_9(\tau{u})$ are the corresponding connected components not containing 2. Therefore, we infer that $R_{9}(\varepsilon{q})=R_{9}(\tau{u})$.
Using Lemmas~\ref{l:graph-E6} and~\ref{l:restrictions-on-S}$(v)$, we get that either $r\in R_{12}(u)$ or
$p=2$ and $r\in R_{8}(u)$. Assume the latter case holds. 
By Lemma~\ref{zsigm}, there exists $s\in R_1(u)\cup R_2(u)$. It follows from Lemma~\ref{l:graph-E6} that $r$ and $s$ are adjacent in $\Gamma(S)$, so they are adjacent in 
$\Gamma(G)$. Using again Lemma~\ref{l:graph-E6}, we see that $t(s,S)=3$ and $s\in R_{12}(q)\cup R_3(\varepsilon{q})$, so $t(s,L)=5$. Now equality $t(s,L)-t(s,S)=2$ contradicts Lemma~\ref{l:restrictions-on-S}$(ii)$. Thus, we get that $r\in R_{12}(u)$.

Since $r$ divides $u^{12}-1=p^{12l}-1$, we infer that $12k$ divides $12l$.
Therefore, there exists a positive integer $t$ such that $tk=l$.
By Lemma~\ref{zsigm}, there exists $a\in R_{12l}(p)$. Then $a\in R_{12}(u)$
and hence there exists an integer $x$ such that $a\in R_x(q)$.
So $a$ divides $q^x-1=p^{kx}-1$ and hence $kx$ is divisible by $12l=12kt$. This implies that 
$x$ is divisible by $12t$. Hence, $x=12$ and $t=1$, which implies that $k=l$ and $u=q$.
If $\varepsilon\ne\tau$, then $r_{9}(q)\in\pi(S)\setminus\pi(G)$ or $r_{18}(q)\in\pi(S)\setminus\pi(G)$. Therefore, we see that $S\simeq L$, as claimed.
\end{proof}

\section{Proof of the main theorem}

In this section, we prove Theorem~\ref{t:1} and Corollary~\ref{cor:1}.
Let $L=E_6^\varepsilon({q})$, where $q=p^k$ for a prime $p$ and $\varepsilon\in\{+,-\}$.
First we show that each group $G$ having the Gruenberg--Kegel graph as $L$ is isomorphic to a subgroup of $\Aut L$ containing $L$, and then we explicitly describe all such groups $G$. 

\begin{prop}\label{E_6_Covers} 
Let $G$ be a group with $\Gamma(G)=\Gamma(L)$. Then $G$ is isomorphic to a group $H$ such that
$L\leq H\leq\Aut L$.
\end{prop}
\begin{proof}
By Proposition~\ref{p:quasirecognition},
there exists a normal nilpotent subgroup $K$ of $G$
such that, up to an isomorphism, $L\leq G/K\leq\Aut L$.
Assume that $K\neq 1$.
Then we can assume that $G$ is of minimal order among all such groups. Let $r$ be a prime divisor of $|K|$. Since $K$ is nilpotent, we have $K=P \times U$, where $P$ is a Sylow $r$-subgroup of $K$ and $r$ does not divide $|U|$. Let $N=U \times \Phi(P)$ be a normal subgroup of $G$. Since $\Gamma(G/N)$ is a subgraph of $\Gamma(G)$ and $\Gamma(L)$ is a subgraph of $\Gamma(G/N)$, we infer that $\Gamma(G/N)=\Gamma(L)$. By the minimality of $G$, we have $N=1$ and, therefore, $K$ is an elementary abelian $r$-group.
By Lemma~\ref{semid}, we may assume that $G=K \rtimes X$, where $L\leq X\leq\Aut L$.

As was mentioned in Lemma~\ref{l:v=p}, the group $E_6^\varepsilon(q)$ includes a subgroup $S$ isomorphic to $F_4(q)$ and a subgroup $T$ isomorphic to ${}^3D_4(q)$.
Suppose that $r \not \in \{p\}\cup R_{12}(q) \cup R_{3}(\varepsilon q)$.  
By Lemma~\ref{l:r24}, $r$ is adjacent to each element from $R_{12}(q)$ in $\Gamma(KT)$, so $\Gamma(G) \not = \Gamma(L)$, a contradiction.

Suppose that $r=p$. By Lemma~\ref{Unisingular}, $T$ is unisingular, and therefore $p$ is adjacent to $r_{12}(q)$ in $\Gamma(KT)$; contradiction with Lemma~\ref{l:graph-E6}.

Suppose that $r \in R_{12}(q) \cup R_3(\varepsilon{q})$. 
Using \cite[Table II]{DerizFak91},
we see that the Sylow $r_4(q)$-subgroups of $L$ are noncyclic, so Lemma~\ref{l:noncyclic} implies that
$r_4(q)$ is adjacent to $r$ in $\Gamma(L)$; a contradiction with Lemma~\ref{l:graph-E6}.

Thus, we have $K=1$ and, therefore, $L\leq G\leq\Aut L$, as claimed.
\end{proof}

Before describing all possible groups $G$ and completing the proof of Theorem~\ref{t:1}, we shall briefly discuss the structure of the automorphism group of $L$.
We follow the notation and results of \cite[Section~2]{Zv16}.
Recall that $L=E_6^\varepsilon(q)$, where $q=p^k$. 
Denote by $H$ a simple algebraic group of type $E_6$ over the
algebraic closure of the field of order $p$. 
We also fix a field automorphism $\varphi_p$ of $H$ which generates the group of all field automorphisms, i.e., $\varphi_p$ acts on the root elements by the rule $\varphi_p(x_\alpha(t)) = x_\alpha(t^p)$ (see [5, Thm. 1.15.4a]). Denote by $\gamma$ a graph automorphism of $H$ of order 2 induced by the nontrivial symmetry of the Dynkin diagram (see [5,
Thm. 1.15.2a]). If $\varepsilon=+$, then we put $\sigma =\varphi_p^k$, while if $\varepsilon=-$, then we put $\sigma=\varphi_p^k\gamma$. If $K=O^{p'}(C_H(\sigma))$, then $K/Z(K)=L$ and $\gamma$ induces a graph automorphism of $L$ of order 2, which we denote by the same letter, while $\varphi_p$ induces an automorphism $\varphi$ of $L$ of order $k$, for $\varepsilon=+$, and of order $2m$ for $\varepsilon=-$. 
Now
$$\Aut L=\begin{cases}
\Inndiag L\rtimes\langle\langle\varphi\rangle\times\langle \gamma\rangle\rangle,\text{ if }\varepsilon=+\\
\Inndiag L\rtimes\langle\varphi\rangle, \text{ where }\varphi^m=\gamma,\text{ if }\varepsilon=-
\end{cases}.$$

Moreover, $|\Outdiag L|=(3, q-\varepsilon1)$. Denote by $\delta$ a diagonal automorphism of $L$, generating $\Inndiag L$ modulo $L$, and put $d=(3, q-\varepsilon1)$.

We need the following statement witch includes formulas $(3)$ and $(5)$ from Section 2 of \cite{Zv16}.

\begin{lemma}\label{l:spectrum-aut}
Let $\alpha\in\langle\varphi\rangle$ and $n=|\alpha|$, where if $\varepsilon=-$, we assume that $n$ is odd.
Then
$$\omega(L\rtimes\langle\alpha\rangle)=\bigcup\limits_{r|n}r\cdot\omega(E_6^\varepsilon(q^{1/r}))\text{ and }\omega(\Inndiag L\alpha)=n\cdot\omega(\Inndiag E_6^\varepsilon(q^{1/n})).$$
\end{lemma}

Here by $\omega$ of a coset we mean the set of element orders of that coset.
Now we are ready to prove the main theorem. We will use automorphisms $\varphi$, $\gamma$, and $\delta$ of $L$ introduced above.

\begin{proof}[Proof of Theorem~\ref{t:1}]
Let $G$ be a group with $\Gamma(G)=\Gamma(L)$. Then $L\leq G\leq\Aut L$ by Proposition~\ref{p:quasirecognition}.
We can assume that $G\neq L$.

First we show that $G/L$ is a 3-group.
We follow line by line the proof of \cite[Theorem~1]{Zv16}
and see that if there exists $r\in\pi(G/L)\setminus\{2,3\}$,
then $2$ and $R_9(\varepsilon{q})$ lie in one connected component; a contradiction. If $2\in\pi(G/L)$, then $2$ lies in the same connected component with $R_9(\varepsilon{q})$ 
or $R_{12}(q)$; a contradiction. Thus, $\pi(G/L)=\{3\}$, as claimed.

Suppose that $d=1$. Then $G/L$ is a 3-subgroup of $\langle\varphi\rangle\times\langle \gamma\rangle$ or $\langle\varphi\rangle$ depending on $\varepsilon$. Since $\gamma$ has order two, we see that $G/L$ is a cyclic 3-subgroup of $\langle\varphi\rangle$.
Denote a generator of $G/L$ by $\alpha$. Then $G=S\rtimes\langle\alpha\rangle$.
Let $m$ be a positive integer such that $|\alpha|=3^m$. Then Lemma~\ref{l:spectrum-aut} implies that
$$\omega(S\rtimes\langle\alpha\rangle)=\bigcup\limits_{j=0}^{m-1}3^j\cdot\omega(E_6^\varepsilon(q^{1/3^{j}})).$$
Since $E_6^\varepsilon(q^{1/3^{j}})$ is a subgroup of $L$, 
possible new edges in $\Gamma(G)$ are between 3 and $r_i(\varepsilon{q^{1/3^j}})$, where 
$i\in\{1,2,3,4,5,6,8,9,12\}$. Denote for each $j\in\{1,\ldots,m-1\}$ the power $q^{1/3^j}$ by $q_j$. 
By Lemma~\ref{calc}, we see that if $i$ is not divisible by 3,
then $r_i(\varepsilon{q_j})\subseteq R_i(\varepsilon{q})$, while $r_3(\varepsilon{q_j})\in R_1(\varepsilon{q})$,
$r_6(\varepsilon{q_j})\in R_2(\varepsilon{q})$, $r_9(\varepsilon{q_j})\in R_1(\varepsilon{q})\cup R_3(\varepsilon{q})$, and $r_{12}(q_j)\in R_4(q)$.

Recall that $3$ is nonadjacent in $\Gamma(L)$ only to elements of 
$R_8(q)$ if $p=3$, $R_{9}(\varepsilon{q})$, and $R_{12}(q)$.
So we see that if $p\neq3$, then no new edges appear in $\Gamma(G)$,
whereas if $p=3$, then $3$ is adjacent to some $r_{8}(q)$ in $\Gamma(G)$, so $\Gamma(G)\neq\Gamma(L)$. This case is done.

Assume that $d=3$, i.e, 3 divides $q-\varepsilon1$.
Suppose that $G$ contains $\delta$.
Then $\Inndiag L\leq G$ and hence $3$ is adjacent to $r_9(\varepsilon{q})$ by \cite[Theorem~1]{ButGrech23}. Denote by $\overline{\delta}$ the image of $\delta$ in $(\Aut L)/L$.
Since $G/L$ is a 3-group, we see that $G/L$ does not contain 
$\overline{\delta}\gamma$, $\overline{\delta}^2\gamma$, and $\gamma\varphi^i$ for $i\neq0$ and $\varepsilon=-$.
Write $k=3^ma$, where $(a,3)=1$ and denote $\alpha=\varphi^{a}$, so $|\alpha|=3^m$.

Note that if $\varepsilon=-$, automorphisms $\alpha$ and $\delta$ commute by \cite[Theorem 2.5.12(g)]{GoLySo98}, 
while if $\varepsilon=+$, then $\alpha$ commutes with both $\delta$ and $\gamma$.
This implies that $G/L$ is a subgroup of $\langle\overline{\delta}\rangle\times\langle\alpha\rangle$. Therefore, $G/L$ is a cyclic subgroup generated by $\overline{\delta}\alpha^j$ of $\alpha^j$ for some $j\neq0$.

Since $k$ is divisible by 3, we get that $q-\varepsilon1=(q^{1/3}-\varepsilon1)(q^{2/3}+\varepsilon{q^{1/3}}+1)$ is divisible by 9, so $3$ is adjacent to all elements of $R_8(q)$ 
in $\Gamma(L)$ by Lemma~\ref{l:graph-E6}.

Suppose that $G/L$ is generated by some power of $\alpha$.
Similarly to the case $d=1$, we find that $\Gamma(G)=\Gamma(L)$ since 3 is adjacent to elements of $R_8(q)$ in $\Gamma(L)$.

It remains to consider the case when $G/L$ is generated by $\overline{\delta}\alpha^j$, where $1\leq j<m$.
Note that $G$ is the union of cosets $\Inndiag L\alpha^{jb}$, where $b$ runs over $\{1,\ldots,|\alpha^j|-1\}$. We show that 
every edge in $\Gamma(G)$ between primes $r$ and $s$, corresponding to elements $x\in\Inndiag L\alpha^{jb}$ of order $rs$, belongs to $\Gamma(L)$.
We know that $\omega(\Inndiag L\alpha^{jb})=3^{bj}\cdot\omega(\Inndiag E_6^\varepsilon(q^{1/3^{jb}}))$ by Lemma~\ref{l:spectrum-aut}. Denote $q_{b}=q^{1/3^{jb}}$.
As above, we see that if $i$ is not divisible by 3,
then $r_i(\varepsilon{q_b})\subseteq R_i(\varepsilon{q})$, while $r_3(\varepsilon{q_b})\in R_1(\varepsilon{q})$, $r_6(\varepsilon{q_b})\in R_2(\varepsilon{q})$, $r_9(\varepsilon{q_b})\in R_1(\varepsilon{q})\cup R_3(\varepsilon{q})$, and $r_{12}(q_b)\in R_4(q)$.
Therefore, $\omega(\Inndiag(E_6^\varepsilon(q)))$ does not contain elements of $R_9(\varepsilon{q})$ and $R_{12}(q)$, so $\Gamma(G)=\Gamma(L)$. The theorem is proved.
\end{proof}

It remains to prove Corollary~\ref{cor:1}.
\begin{proof}[Proof of Corollary~\ref{cor:1}]
If $p=3$, we get that $h(L)=1$ by Theorem~\ref{t:1}. So let $p\neq3$.
Write $q=p^k$ and $k=3^ma$, where $(a,3)=1$.
Denote a field automorphism of $L$ of order $3^m$ by $\alpha$.
If $(q-\varepsilon1,3)=1$, then the proof of Theorem~\ref{t:1}
implies that a group $G$ has the same Gruenberg--Kegel graph as $L$ if and only if
$G\simeq L\rtimes\langle\alpha^j\rangle$, where $0\leq j<3^m$. Therefore, $h(L)=m+1$.

If $(q-\varepsilon1,3)=3$, then the proof of Theorem~\ref{t:1}
implies that a group $G$ has the same Gruenberg--Kegel graph as $L$ if and only if
$G\simeq L\rtimes\langle\alpha^j\rangle$, where $0\leq j<3^m$,
or, up to an isomorphism, $L\leq G\leq\Aut L$ and $G/L=\langle\delta\alpha^j\rangle$,
where $1\leq j<3^m$ and $\delta$ is the image of a diagonal automorphism of $L$. Therefore, $h(L)=2m+1$.
\end{proof}

\section{Acknowledgments}	
The authors express their gratitude to Prof. Maria Grechkoseeva for fruitful discussions on automorphism groups of simple groups.

The research of the third author was carried out within the framework of the Sobolev
Institute of Mathematics state contract (project FWNF-2026-0017). Also the third author thanks the Sino-Russian Mathematics Center at Peking University for the invitation and hospitality; the text of this article was finalized during that visit.

\end{document}